\documentclass[11pt,english]{smfart}

\usepackage[utf8]{inputenc}
\usepackage[T1]{fontenc}
\usepackage[english]{babel}

\usepackage{amsmath,amssymb,amscd,amsbsy,bm,bbm,mathrsfs,mathtools}
\usepackage{euscript}
\usepackage{faktor}
\usepackage{scalerel}
\usepackage{manfnt}
\usepackage{graphicx}
\usepackage{tikz-cd}
\usepackage{physics}

\usepackage[text={150mm,251mm},centering,marginparwidth=75pt]{geometry}
\usepackage[dvipsnames]{xcolor}
\usepackage{colortbl}
\usepackage{color}

\usepackage{enumitem}

\setlist[itemize]{
  wide=0pt,
  labelwidth=2em,
  labelsep*=0em,
  itemindent=0pt,
  leftmargin=\dimexpr\labelwidth + \labelsep\relax,
  noitemsep,
  topsep=1ex
}

\setlist[enumerate]{
  wide=0pt,
  labelwidth=2em,
  labelsep*=0em,
  itemindent=0pt,
  leftmargin=\dimexpr\labelwidth + \labelsep\relax,
  noitemsep,
  topsep=1ex,
  label=(\alph*)
}

\usepackage[
  colorlinks,
  linkcolor=BrickRed,
  citecolor=Green,
  urlcolor=Cerulean,
  hypertexnames=true
]{hyperref}

\usepackage{smfhyperref}
\usepackage[hyperpageref]{backref}

\usepackage{cleveref}
\usepackage{nameref}

\usepackage{datetime}
\usepackage{comment}
\usepackage{cite}
\usepackage[all]{xy}
\usepackage{marginnote}
\usepackage{interval}
\usepackage{letltxmacro}
\usepackage{xspace}

\allowdisplaybreaks

\makeatletter
\newcommand{\crefnames}[3]{%
  \@for\next:=#1\do{%
    \expandafter\crefname\expandafter{\next}{#2}{#3}%
  }%
}
\makeatother

\newtheorem{thmx}{Theorem}
 
\newtheorem{theorem}{Theorem}[section]
\newtheorem{lemma}[theorem]{Lemma}

\newtheorem{proposition}[theorem]{Proposition}
\newtheorem{corollary}[theorem]{Corollary}

\newtheorem{definition}[theorem]{Definition}
\newtheorem{remark}[theorem]{Remark}

\newlist{thmlist}{enumerate}{1}

\setlist[thmlist]{
  font=\normalfont,
  label=(\roman*),
  ref=\thetheorem.(\roman{thmlisti})
}

\newlist{thmenum}{enumerate}{1}

\setlist[thmenum]{
  font=\normalfont,
  label=(\roman*),
  ref=\thetheorem.(\roman{thmenumi})
}

\newlist{corlist}{enumerate}{1}

\setlist[corlist]{
  font=\normalfont,
  label=(\roman*),
  ref=\thecorx.(\roman{corlisti})
}

\crefname{theorem}{Theorem}{Theorems}
\crefname{thmx}{Theorem}{Theorems}
\crefname{lemma}{Lemma}{Lemmas}
\crefname{claim}{Claim}{Claims}
\crefname{proposition}{Proposition}{Propositions}
\crefname{corollary}{Corollary}{Corollaries}
\crefname{corx}{Corollary}{Corollaries}
\crefname{conjecture}{Conjecture}{Conjectures}
\crefname{definition}{Definition}{Definitions}
\crefname{remark}{Remark}{Remarks}
\crefname{example}{Example}{Examples}
\crefname{assumption}{Assumption}{Assumptions}

\numberwithin{equation}{section}

\newcommand{\C}{\mathbb{C}}
\newcommand{\R}{\mathbb{R}}
\newcommand{\Q}{\mathbb{Q}}
\newcommand{\Z}{\mathbb{Z}}
\newcommand{\Zar}{\mathrm{Zar}}
\newcommand{\Aff}{\mathrm{Aff}}
\newcommand{\K}{\mathbb{K}}
\newcommand{\im}{\mathrm{im}}
\newcommand{\orb}{\mathrm{orb}}
\newcommand{\Hom}{\mathrm{Hom}}
\newcommand{\End}{\mathrm{End}}
\newcommand{\Gal}{\mathrm{Gal}}
\newcommand{\id}{\mathrm{id}}

\newcommand{\Tor}{\mathrm{Tor}}

\newcommand{\fku}{\mathfrak{u}}

\newcommand{\GL}{\mathrm{GL}}
\newcommand{\reg}{\mathrm{reg}}
\newcommand{\un}{\mathrm{u}}
\newcommand{\nonu}{\mathrm{nu}}
\newcommand{\ab}{\mathrm{ab}}
\newcommand{\BBH}{\mathbb{H}}
\newcommand{\W}{\mathbb{W}}

\newcommand{\V}{\mathbb{V}}
\newcommand{\red}{\mathrm{red}}
\newcommand{\pbar}{\overline{\partial}}

\begin{document}

\title[]{On the holomorphic convexity of linear coverings over compact K\"ahler surfaces}

\author{Yuan Liu}

\email{lexliu@hku.hk}

\address{
Department of Mathematics,
The University of Hong Kong,
Pokfulam Road, Hong Kong
}

\urladdr{https://sites.google.com/view/yuan-lius-website}

\date{\today}

\begin{abstract}
We prove that any linear covering over a compact K\"ahler surface without two ends is holomorphically convex. In particular, this gives a different proof of the linear Shafarevich theorem in complex dimension two. As a consequence, we obtain a generalization of Napier's criterion on holomorphic convexity for compact K\"ahler surfaces in the linear setting, removing his restriction that the Cartan--Remmert reduction is two-dimensional. Furthermore, we generalize a theorem of Lasell--Ramachandran to arbitrary complex linear representations of the fundamental groups of compact K\"ahler manifolds (not necessarily surfaces), explaining why infinite chains of compact subvarieties with finite componentwise monodromy are ruled out in the corresponding linear coverings.

The surface hypothesis in the main theorem is sharp. For every $n\geq 3$, a suitable embedding of Cousin's classical example into higher dimensions yields a compact K\"ahler $n$-fold with a one-ended linear covering which is not holomorphically convex. Besides, we provide a geometric criterion of holomorphic convexity of $\Z$-coverings from proper holomorphic fibration over curves.
\end{abstract}

\makeatletter
\def\subjclassname{\textup{2020} Mathematics Subject Classification}
\makeatother

\maketitle
\tableofcontents

\section{Introduction and main results}

\subsection{Background and history}
The \textit{Shafarevich conjecture on uniformization} asks the following:\\
\textit{Question:} Is the universal covering of a smooth projective variety, or more generally of a compact K\"ahler manifold, holomorphically convex?

Holomorphic convexity means that for any infinite sequence of points without accumulation points in the covering, we can always find a holomorphic function which is unbounded on that sequence. Equivalently, it admits a proper holomorphic surjection onto a Stein space with connected fibers, which is called the Cartan--Remmert reduction. In particular, there exists at least one nonconstant holomorphic function on the universal covering if it is noncompact.

This conjecture has been studied by many people, starting with compact K\"ahler surfaces. For example, the case of elliptic surfaces was studied by Gurjar and Shastri \cite{GurjarShatri85}; a general criterion for surfaces was given by Napier in \cite{Napier90}, especially when the Cartan--Remmert reduction has complex dimension two. Reductive coverings over smooth projective surfaces were studied by Katzarkov and Ramachandran \cite{KatzarkovRamachandran98}, and they showed that any reductive regular covering without two ends is holomorphically convex. A proposal for proving holomorphic convexity of linear coverings over smooth projective surfaces was also given by Katzarkov in \cite{Katzarkov97}.

For the general-dimensional case, an ambitious project for proving the conjecture was initiated by Campana \cite{Campana94} and Koll\'ar \cite{Kollar93,Kollar95book} independently. Under this project, we have the following partial list of results, including \cite{Katzarkov97jdg,LeroyThesis,Eyssidieux04,EKPR12,CCE15}; the strongest general positive result to date is that the conjecture holds if the K\"ahler group is linear. The development consists of two parallel approaches, corresponding to different properties of representations of K\"ahler groups:
\begin{itemize}
    \item The nilpotent case, through the Malcev covering, for smooth projective manifolds was proved by Katzarkov \cite{Katzarkov97jdg} using the Deligne--Morgan--Hain mixed Hodge structure on the Malcev completion of K\"ahler groups \cite{Deligne71II,Morgan78,Hain87I}; it was later generalized by Leroy \cite{LeroyThesis} to compact K\"ahler manifolds using Hain's higher Albanese map \cite{Hain85,HainZucker87,Hain87}. For this part, mixed Hodge structures are an essential input.
    \item The reductive case needs substantially different methods, mainly the construction of harmonic maps \cite{EellsSampson64,Corlette88} and their pluriharmonicity for K\"ahler domains; in the archimedean case, this plurisubharmonicity is due to Siu \cite{Siu80}, and in the non-archimedean case, to Gromov--Schoen \cite{GromovSchoen92}. Works in this spirit include \cite{KatzarkovRamachandran98,mok97,Eyssidieux04}.
\end{itemize}
The combination of these two ingredients is far from trivial and requires deep results on variations of mixed Hodge structure constructed by Hain in \cite{Hain98} and by Eyssidieux--Simpson in \cite{EyssidieuxSimpson11}. These two ingredients from the nilpotent and reductive cases, together with variations of mixed Hodge structure, led to the proof of the linear Shafarevich conjecture in the smooth projective setting by Eyssidieux--Katzarkov--Pantev--Ramachandran in \cite{EKPR12}, later generalized to the compact K\"ahler case by Campana--Claudon--Eyssidieux in \cite{CCE15}. Hereforth, we will call it a \textit{linear Shafarevich theorem}. Parallel developments for smooth quasi-projective varieties have also been intensively studied; for this noncompact case, see \cite{Deng25,Bakker26} and the references therein.

A distinct line of research related to the Shafarevich conjecture was developed by Napier and Ramachandran in a series of works \cite{NR95,Ramachandran96,NR97,NR01,NR08,NR16,NR19}, where they studied the so-called Bochner--Hartogs dichotomy. Note that the conjecture is naturally connected to the topological notion of ``ends'', and they use restrictions on the number of ends as a natural input. Our \cref{thmx: linear cover}, including previous results \cref{thm: reductive cover,thm: nilp cover} \cite{Liu23,Liu24}, are all in the same spirit. More precisely, for regular coverings of compact K\"ahler manifolds, under the relevant hypotheses, one alternative of this dichotomy yields a proper holomorphic fibration onto an open Riemann surface with connected fibers; consequently, these coverings are holomorphically convex. The other alternative, say $H_c^1(\widehat X,\mathcal O_{\widehat X})=0$, remains less understood in relation to the Shafarevich conjecture and deserves further attention.

\subsection{Main results of present paper}
This paper focuses on surfaces and reflects the above developments in proving the linear Shafarevich conjecture. For the reductive case, the result of Katzarkov and Ramachandran \cite{KatzarkovRamachandran98} was generalized from smooth projective surfaces to compact K\"ahler surfaces by the author in \cite{Liu23}. Precisely, we have
\begin{theorem}[Reductive case,
\cite{Liu23}, Theorem 4.1]
\label{thm: reductive cover}
Let $X_\rho$ be a reductive covering of a compact
K\"ahler surface $X$. If $X_\rho$ does not have
two ends, then it is holomorphically convex.
\end{theorem}

For the essential ingredient concerning nilpotent coverings, the following result was proved by the author in \cite{Liu24} for virtually nilpotent coverings:
\begin{theorem}[Nilpotent case,
\cite{Liu24}, Theorem A]
\label{thm: nilp cover}
Let $X_\rho$ be a virtually nilpotent covering
of a compact K\"ahler surface. If $X_\rho$
does not have two ends, then it is
holomorphically convex.
\end{theorem}

Here, with these two inputs prepared, we aim to prove the following:
\begin{thmx}\textup{\textbf{(Linear case, \cref{thm: linear cover})}}\label{thmx: linear cover}
Let $X$ be a compact K\"ahler surface, and $\rho: \pi_1(X)\to \GL_N(\C)$ be a linear representation. Set $X_\rho=\widetilde{X}/\ker(\rho)$ be the associated intermediate regular covering, and we assume that it does not have two ends, then $X_\rho$ is holomorphically convex.
\end{thmx}
As a direct consequence, since the universal covering of any compact K\"ahler manifold has at most one end (\cite{Gromov89,ABR92}), we provide a different proof of the linear Shafarevich theorem for compact K\"ahler surfaces.

Here the condition ``without two ends'' is sufficient to guarantee holomorphic convexity only in complex dimension two. In higher dimensions, we can take a suitable embedding of Cousin's example to obtain a linear covering with one end that is not holomorphically convex; see \cite[Example~2.7]{Liu24}. More precisely, it is a covering with non-constant holomorphic functions, while it is not holomorphically convex. Note that the failure of holomorphic convexity can occur only for coverings with one or two ends. Indeed, any covering over a compact K\"ahler manifold with at least three ends admits a proper holomorphic fibration onto a Riemann surface by the three-ends theorem of Napier--Ramachandran \cite[Theorem~1]{NR95}; this is equivalent to the covering is holomorphically convex by \cref{lem: hc iff proper fibration at least two ends} and \cref{rmk: NR three ends}.

In complex dimension two, we have more tools to determine holomorphic convexity, especially Napier's criterion \cite{Napier90} (see \cref{thm: Napier's criterion}), which says that, provided the Cartan--Remmert reduction of the lower holomorphically convex covering has complex dimension two, the absence of infinite chains of compact curves in the upper covering ensures its holomorphic convexity. For an infinite chain, we mean a compact analytic curve with the normalization of each of its irreducible component has a finite images in that of the ambient surface, while the fundamental group of the curve itself has infinite image. With \cref{thm: linear cover}, we are able to remove this restriction on the Cartan--Remmert reduction, while assuming that the upper covering is linear, see  \cref{rmk: compare with Napier's criterion} for a comparison with Napier's criterion.
\begin{thmx}[Variant of Napier's criterion under linear assumption, \cref{cor: linear lift}]
Let $X_2\to X_1\to X$ be a tower of infinite covering over a compact K\"ahler surface $X$. If $X_1$ is holomorphically convex and $\Gal(X_2/X)$ is linear, then $X_2$ is holomorphically convex. 
\end{thmx}

Due to the importance of these infinite chains, it is worth noting that if holomorphic convexity is expected, such chains cannot exist. Since the linear Shafarevich conjecture is known, these infinite chains should be invisible to linear representations. In fact, this is one of the main results of Lasell--Ramachandran \cite{Lasell-Ramachandran96} (\cite[Theorem 4.1]{Lasell-Ramachandran96}, or see \cref{thm: Lasell--Ramachandran}), where they showed that these infinite chains are invisible under \textit{semisimple} representations over $\C$, and over fields $\K$ of positive characteristic with finitely many exceptional places. Their results were generalized by Ya Deng and the author to the quasi-projective setting in \cite{DengLiu23}. A parallel result in the nilpotent case was proved in \cite{Liu24} (see \cref{prop: nilpotent finiteness propagation}); and now, using a similar method involving flat connection matrices, we establish a Lasell--Ramachandran type theorem for arbitrary \textit{complex} linear representations. Note that this holds for general dimension, not necessary surfaces.
\begin{thmx}[Lasell--Ramachandran type theorem, \cref{thm: rho finiteness propagation linear}]
Let $X$ be a compact K\"ahler manifold and let $\rho:\pi_1(X)\to \GL_N(\C)$ be a linear representation. Let $Z\subset X$ be any connected reduced compact analytic subvariety. If the image under $\rho$ of the fundamental group of a smooth model of each irreducible component of $Z$ is finite, then the image $\rho(\pi_1(Z))$ is also finite.
\end{thmx}
We call this the \textit{$\rho$-finiteness propagation} property and regard it as a lemma in preparation for proving the linear Shafarevich conjecture, rather than as a consequence of the $\rho$-Shafarevich morphism; see \cref{rmk: why not use shafarevich map}.

Finally in \cref{sec: Remark on two-ended coverings}, with the observation that the multi-endedness of a holomorphiclly convex covering over a compact complex manifold can only come from that of open Riemann surface base in the Cartan--Remmert reduction (see \cref{lem: hc iff proper fibration at least two ends}), we give the precise geometric criterion for the holomophic convexity of the $\Z$-covering over any connected compact complex manifold:
\begin{thmx}[\cref{cor: two ends hc iff fibration}]
The $\Z$-covering over a connected compact complex manifold is holomorphically convex if and only if it admits a proper holomorphic fibration onto a Riemann surface with connected fibers.
\end{thmx}
Other criterion related to \cref{thmx: linear cover} and the BNS-criterion on K\"ahler groups by Delzant \cite{Delzant10} are also stated there.

\subsection{Proof strategy}
With the main theorem and its consequences introduced, we now sketch the proof strategy and explain which additional properties in dimension two are helpful.

We first consider the semisimplification $\sigma\coloneqq \rho^{\mathrm{ss}}$, which gives a tower of coverings
$$X_\rho\to X_\sigma\to X.$$
To apply \cref{thm: reductive cover}, we need $X_\sigma$ not to have two ends. Therefore, we have the following substantially different situations:
\begin{enumerate}
    \item[(A)] $X_\sigma$ does not have two ends;
    \item[(B)] $X_\sigma$ has two ends.
\end{enumerate}

For case \textup{(A)}, we know that $X_\sigma$ is holomorphically convex by \cref{thm: reductive cover}.

The first main advantage in the surface case is that the Cartan--Remmert reduction has complex dimension one or two, provided that $X_\sigma$ is noncompact. If it is two, Napier's criterion can be applied; if it is one, say $r:X_\sigma\to R$, with $R$ a Stein space, we can take the quotient by the induced action of the deck group $\Gal(X_\sigma/X)$ to obtain a holomorphic fibration
$$f:X\to C.$$
The importance of this fibration is already very explicit in the nilpotent case \cite{Liu24}: we need to study the naturally associated short exact sequence
$$1\to N\to \pi_1(X)\to Q\coloneqq \pi_1^\orb(C)\to 1,$$
and the resulting Lyndon--Hochschild--Serre spectral sequence. Another consequence of this fibration is that we have a variation of Hodge structure $\BBH_\R\coloneqq(R^1f_*^\reg \underline{\R})^\vee$ on the regular part of $C$, together with a natural quotient real local system associated with the abelianization of the fiber monodromy. The main distinction in the linear case is that the $Q$-action on this quotient may be nontrivial; in the nilpotent case, we can instead work with a further quotient on which the $Q$-action is trivial, see \cite[\S~3.2]{Liu24}, especially the $H$ defined there.

Precisely, consider the natural $Q$-module
$$V=(\rho(N)_\ab/\Tor)\otimes_\Z\R,$$
where the $Q$-action is well-defined because the conjugation action of $N$ on $\rho(N)_\ab$ is trivial. We have a natural homomorphism
$$\varphi:\pi_1(F_t)\twoheadrightarrow N\overset{\rho}{\twoheadrightarrow}\rho(N)
\twoheadrightarrow M\coloneqq\rho(N)_\ab/\Tor,$$
where $F_t$ is a general smooth fiber of $f$. Since $M$ is abelian, $\varphi$ factors through $H_1(F_t;\Z)$, giving a natural surjective homomorphism
$$H_1(F_t;\R)\twoheadrightarrow V.$$
This homomorphism is compatible with the monodromy action (say the $\Q$-conjugation action here) and therefore induces a natural quotient of real local systems
$$\BBH_\R\twoheadrightarrow\V$$
over the regular part of $C$.

Although $\BBH_\R$ is a real variation of Hodge structure, its quotient $\V$ does not necessarily underlie one. By Deligne's semisimplicity \cite{Deligne71II} of $\BBH_\C$, we can decompose it into irreducible local systems. We collect the unitary components and denote their direct sum by $\BBH_\un$; the direct sum of the remaining nonunitary components is denoted by $\BBH_\nonu$. Similarly, we obtain a decomposition
$$\V_\C=\V_\un\oplus\V_\nonu.$$
It can be shown, mainly using Deligne's theorem of the fixed part \cite{Schmid73}, that $\V_\nonu$ underlies a real variation of Hodge structure; see \cref{prop: splitting of RVHS}.

Now, using a baby-version of the nilpotent orbit theorem due to Schmid \cite{Schmid73}, we can extend $\V_\nonu$ to a real variation of Hodge structure of weight $-1$ over $C$. We give a direct proof using the fact that the corresponding period domain is a Hermitian symmetric space of noncompact type, and applying the Harish--Chandra realization to obtain its bounded symmetric domain model; see \cref{prop: extension of RVHS}.

Next, for the monodromy action on $\V$ induced by the $Q$-conjugation action, we define
$$T:\Gamma\to Q\to\GL(V).$$
From the Lyndon--Hochschild--Serre spectral sequence and the injectivity of
$$H^2(Q;V)\longrightarrow H^2(\Gamma;V),$$
we obtain a surjection
$$H^1(X;f^*\V)\cong H^1(\Gamma;V)\twoheadrightarrow H^1(N;V)^Q.$$
For the natural homomorphism $\varphi:N\to V$ defined above, we show that it is invariant under the $Q$-action and thus lifts to a cohomology class $[c]\in H^1(X;f^*\V)$. Choosing a cocycle representative $c:\Gamma\to V$ and using the decomposition $V_\C=V_\un\oplus V_\nonu$, we denote its projections onto the unitary and nonunitary parts by
$$c_\un:\Gamma\xrightarrow{c}V_\C\to V_\un,\qquad c_\nonu:\Gamma\xrightarrow{c}V_\C\to V_\nonu.$$
Similarly, we denote the corresponding representations on $V_\un$ and $V_\nonu$ by $T_\un$ and $T_\nonu$, respectively. The transformation law for $c$ is therefore
$$c(\gamma_1\gamma_2)=c(\gamma_1)+T(\gamma_1)c(\gamma_2).$$
Similar transformation laws hold for the unitary and nonunitary parts.

For the unitary part, we use the standard K\"ahler identities with coefficients in a unitary local system (or equivalently, in a \textit{flat} Hermitian holomorphic vector bundle), thanks to the Bochner--Kodaira--Nakano identity. As a result, we construct a pluriharmonic primitive $F_\un$ of a harmonic representative of the cohomology class of $c_\un$ on the universal covering $\widetilde X$ of the compact K\"ahler surface $X$. For the nonunitary part, on the other hand, we use Deligne's Hodge theory with coefficients in a real variation of Hodge structure \cite[\S~2]{Zucker79}, which was generalized to harmonic bundle coefficients by Simpson \cite[\S~2]{Simpson93Higgs}, and construct a primitive $F_\nonu$ of a harmonic representative of the cohomology class of $c_\nonu$ on $\widetilde X$. To obtain a holomorphic map from $F_\nonu$, we pass to the quotient by ``one-half'' of the target vector space, namely, the Hodge filtration $F^0\V$. This is inspired by Hain's construction of higher Albanese maps \cite{Hain87}. These two primitives and their desired properties are summarized in \cref{prop: primitive}.

We are then ready to construct a suitable plurisubharmonic exhaustion function on an intermediate covering $X_2$ below $X_\rho$; see diagram \ref{fig: coverings}. The primitives $F_\un$ and $F_\nonu$ defined on the universal covering $\widetilde X$, after suitable corrections pulled back from the base, give rise to a pluriharmonic map and a holomorphic map on $X_2$, respectively. Together with the pullback of a nonnegative strictly subharmonic exhaustion function on a suitable open Riemann surface (denoted by $C_1$ in diagram \ref{fig: coverings}), we construct a generically strictly plurisubharmonic exhaustion function on $X_2$ and establish its holomorphic convexity by Narasimhan's theorem. We then apply Napier's criterion to conclude the holomorphic convexity of $X_\rho$.

Note that $X_\sigma$ is used only to obtain a holomorphic fibration and the above setup. The main technical theorem connecting the nilpotent and linear cases is the following:
\begin{thmx}[Main technical theorem, \cref{prop: for cartan reduction of dim one}]\label{thmx: Main technical theorem}
Let $X$ be a compact K\"ahler surface, and let $f:X\to C$ be a holomorphic fibration with connected fibers, without multiple fibers, and $g(C)\ge 1$. Denote the associated short exact sequence by
$$1\to N\to \Gamma\coloneqq \pi_1(X)\to Q\coloneqq\pi_1(C)\to 1.$$
Let $\rho:\Gamma\to\GL_n(\C)$ be a linear representation such that $\rho(N)$ is infinite and torsion-free nilpotent, and $\rho(\Gamma)/\rho(N)$ is infinite. Then $X_\rho$ is holomorphically convex.
\end{thmx}
The solution to case \textup{(A)} occupies \cref{subsec: Holomorphic fibration from Cartan--Remmert reduction,subsec: Splitting of real local system,subsec: Local system from holomorphic fibration,subsec: Construction of plurisubharmonic exhaustion function}.

We have now solved case \textup{(A)}, where the holomorphic fibration arises from the Cartan--Remmert reduction of $X_\sigma$. For case \textup{(B)}, we distinguish two subcases: in the first, we apply \cref{thm: nilp cover} directly; in the second, the holomorphic fibration is obtained from a theorem of Delzant \cite{Delzant08}, using his description of the rank-one cohomology jump loci, the BNS invariant, and their connections with holomorphic fibrations on compact K\"ahler manifolds. Once we obtain the desired holomorphic fibration, we can apply \cref{thmx: Main technical theorem}. This is done in \cref{subsec: Case B}.

\section{Napier's criterion and Lasell-Ramachandran type theorem}

In complex dimension two case, the following result is very useful to determine if an infinite covering is holomorphically convex.

\begin{theorem}[Napier, \textup\textbf{Theorem 6.2,\cite{Napier90}}]\label{thm: Napier's criterion}
Let $Y$ be a noncompact smooth holomorphically convex surface, and suppose that $\pi: \hat Y\to Y$ is a covering surface of $Y$. Assume that
\begin{enumerate}[label=(\roman*)]
    \item The Cartan--Remmert reduction of $Y$ has dimension two, and 
    \item $\hat Y$ contains no noncompact connected analytic subsets whose irreducible components are all compact.
\end{enumerate}
Then $\hat Y$ is holomorphically convex.
\end{theorem}
The analytic subsets in (ii) will be called \textit{an infinite chain}. The existence of such an infinite chain on $\hat Y$ will be an obstruction to its holomorphic convexity. In other words, given (i), the condition (ii) is not only sufficient but also necessary for $\hat Y$ being holomorphically convex. For a brief description of Cartan--Remmert reduction, see \cite{Cartan60}.

Condition (ii) is therefore central to our argument. For coverings arising from representations, the obstruction described in this condition can often be ruled out using the following theorem of Lasell--Ramachandran type \cite{Lasell-Ramachandran96} in the case the grounding field has characteristic 0. 
\begin{theorem}[Lasell--Ramachandran
\cite{Lasell-Ramachandran96}, \textbf{Theorem 4.1(a)}]
\label{thm: Lasell--Ramachandran}
Let $X$ be a compact K\"ahler manifold, and let
$Z\subseteq X$ be a connected compact reduced
curve, possibly singular. Write $Z=\bigcup_{i=1}^m Z_i$ for its irreducible decomposition, and let
$f_i:Y_i\to Z_i$ be a smooth model of each irreducible component $Z_i$. Let $\rho:\pi_1(X)\to\GL_N(\C)$ be a
reductive representation. If $\rho\bigl(
\operatorname{Im}(\pi_1(Y_i)\to\pi_1(X))\bigr)$ is finite for every $i$, then $\rho\bigl(\operatorname{Im}(\pi_1(Z)\to\pi_1(X))\bigr)$ is finite.
\end{theorem}
An analogue of this in the smooth quasi-projective setting was given by Deng and the author in \cite{DengLiu23}. Inspired by this result, we give the following definition:
\begin{definition}[$\rho$-finiteness propagation property]
Let $X$ be a compact K\"ahler manifold and let $\rho:\pi_1(X)\to G$ be a group homomorphism. We say that a connected compact reduced analytic subvariety $Z\subset X$ has \textit{$\rho$-finiteness propagation} property if the following holds: if the image under $\rho$ of the fundamental group of a smooth model of each irreducible component of $Z$ is finite, the image
$$\rho\bigl(\operatorname{im}(\pi_1(Z)\to\pi_1(X))\bigr)$$
is also finite.
\end{definition}
\begin{remark}
For each irreducible component $Z_i$, the smooth model $f_i:Y_i\to Z_i$ means a surjective holomorphic map from a connected compact complex manifold $Y_i$. For instance, we can take $Y_i$ a resolution of singularities of $Z_i$. In the case of curves, we usually take the normalization $f_i:Z_i^\nu\to Z_i$, see \cite{Liu24}.
\end{remark}

For the nilpotent case, the following analogue for $X$ a compact K\"ahler surface was given in \cite[Corollary 3.4]{Liu24}. Even though this would be sufficient for this paper, we give here the general result for compact K\"ahler manifolds. The proof is similar to the surface case, which we sketch below.

\begin{proposition}[Generalization of \cite{Liu24}, Corollary 3.4]\label{prop: nilpotent finiteness propagation}
Let $X$ be a compact K\"ahler manifold, and let $\rho:\pi_1(X)\to D$ be a surjective homomorphism onto a nilpotent group. Let $Z\subseteq X$ be any connected reduced compact analytic subvariety, then it has $\rho$-finiteness propagation property.
\end{proposition}

\begin{proof}
Denote the irreducible components of $Z$ as $Z_1,\ldots,Z_m$. For each $i$, let $\nu_i: Y_i\to Z_i$ be a resolution of singularities. Up to replacing $D$ by its torsion-free quotient, we can assume $D$ is torsion-free nilpotent.

By Malcev's theorem, we may regard $D$ as a subgroup of $\mathrm{UT}_N(\C)$, the upper triangular matrics with 1's on the diagonal. Let $E$ be the corresponding fiber bundle over $X$ with fiber $\C^N$, and its monodromy is $\rho$. Denote the connection on $E$ as $\nabla=d+A$. Write $A=\sum_{k=1}^{n-1}A_k$ with $A_k$ of upper-diagnoal index $k$, with $1\le k\le N-1$. Using $\partial\pbar$-lemma, one shows that up to gauge transformation, $\partial A_k=0$, for any $k$. For each $i$, the monodromy of the pulled-back connection on $Y_i$ is trivial. Using induction of $k$ and $\partial A_k=0$, one shows $\nu_i^*A=0$ (see \cite[Lemma~3.3]{Liu24} for details).

It remains to control the monodromy along
paths passing through the singular locus
of $Z$. Let $B\subset X$ be a simply connected
coordinate ball. Choose a horizontal matrix $M$, i.e., satisfying $dM=-AM$ on $B$. Since $\nu_i^*A=0$, the function $M\circ\nu_i$ is locally constant on $\nu_i^{-1}(B)$. Now the map $\nu:\bigsqcup_{i=1}^mY_i\to Z$ is surjective. Its restriction over $Z\cap B$ is therefore a quotient map. Since $M\circ\nu$ is locally constant, it follows that $M|_{Z\cap B}$ is locally constant. Consequently, parallel transport is trivial along every sufficiently short path in $Z$. By concatenation, the monodromy of $\rho$ on $\pi_1(Z)$ is trivial. Therefore $\rho(\pi_1(Z))$ is trivial in $D/\mathrm{Tor}$, i.e., $\rho(\pi_1(Z))$ is finite.
\end{proof}

We now combine the ideas underlying the preceding two results to establish $\rho$-finiteness propagation for arbitrary complex linear representations.

The main difference from the nilpotent case lies in the structure of the associated flat bundle. In the unipotent case, one can choose a filtration whose graded local systems are all trivial of rank one. For a general linear representation, however, the graded local systems are semisimple with various rank. Each graded local system admits a harmonic metric \cite[Theorem~1]{Simpson93Higgs}. After choosing a smooth splitting of the filtration, the flat connection can be expressed in block upper triangular form, with the diagonal blocks corresponding to the semisimple graded local systems and the strictly upper triangular blocks encoding the extension data.

This point of view is closely related to Simpson's
treatment of extensions of semisimple local systems
in \cite[\S 3]{Simpson93Higgs}. There, Simpson introduced the notion of a differential graded category (d.g.c.), generalizing differential graded algebras (d.g.a.) from a single object (i.e., trivial local system here) to multiple objects (i.e., various semisimple local systems here), in order to control extensions between semisimple objects. Another key input is \cite[Lemma 2.1]{Simpson93Higgs}, the principal of two types for harmonic bundles, which is a generalization of the $\partial \pbar$-lemma. 

\begin{theorem}\label{thm: rho finiteness propagation linear}
Let $X$ be a compact K\"ahler manifold, and let $\rho:\pi_1(X)\to \GL_N(\C)$ be a linear representation. Let $Z\subseteq X$ be any connected reduced compact analytic subvariety, then it has $\rho$-finiteness propagation property.
\end{theorem}
\begin{proof}
Write $Z=\bigcup_{i=1}^m Z_i$ into its irreducible components. Let $\sigma=\rho^{\mathrm{ss}}$ be the semi-simplification of $\rho$, then by the theorem of Lasell--Ramachandran (\cref{thm: Lasell--Ramachandran}), $\sigma(\im(\pi_1(Z)\to \pi_1(X)))$ is finite. Up to taking a finite cover of $X$, and work on each connected component of the lift of $Z_i$, we are reduced to
\begin{equation}\label{eq: ss trivial on Z}
\sigma(\im(\pi_1(Z_i)\to \pi_1(X)))=\{1\}.
\end{equation}

Let $(E,\nabla)$ be a flat bundle associated with $\rho$. Take a filtration by flat sub-bundles:
$$0=E_0\subset E_1\subset \cdots \subset E_r=E$$
whose graded quotients $F_i=E_i/E_{i-1}$ are all semisimple flat bundles; under the terminology of Simpson, it is a Harmonic bundle. Let $F=\bigoplus_{i=1}^rF_i$ be the block-wisely diagonal, and write $D=\sum D_i$ for the direct sum of flat connections on each graded piece. Choose $h_i$ to be a harmonic metric on $F_i$, and write $D=D'+D''$ as the operators defined by Simpson (see \cite[p.13]{Simpson93Higgs}) on harmonic bundles. From flatness, we get
$$DA+A\wedge A=0\implies DA_k+\sum_{\substack{p+q=k\\p\ge 1,q\ge 1}} A_p\wedge A_q=0,\ \forall k\ge 1.$$
Note here $k$ in $A_k$ is the upper-triangular index for \textit{blocks}. We now use induction on $k$ to show, up to gauge, 
\begin{equation}\label{eq: partial A k is zero}
D' A_k=0
\end{equation}
For $k=1$, $D A_1=0$, then by Hodge decomposition, $A_1=D\phi_1+h_1$, with $h_1$ harmonic, then gauge $\exp(-\phi_1)$ maps $A_1$ to $h_1$ satisfying $D'A_1=0$. Assume it is true for $p<k$, then 
$$D'DA_k=-\sum_{p+q=k}D'A_p\wedge A_q+\cdots=0;$$
thus $DA_k$ is $D'$-, $D''$-closed, by \cite[Lemma~2.1]{Simpson93Higgs}, we have $u_k$ such that $DA_k=D'D''u_k$, i.e., $D(A_k+D'u_k)=0$. By the Hodge decomposition of $D$, we get
$$A_k+D'u_k=D\phi_k+h_k$$
for some $h_k$ harmonic. Thus the gauge $\exp(-\phi_k)$ transfers $A_k$ to $h_k-D'u_k$ which is $D'$-closed. From now on, we apply such gauge and assume $D'A_k=0$ for each $k$.

Write $Z=\bigcup_{i=1}^m Z_i$ for the decomposition
into irreducible components, and let
$\nu_i:Y_i\to Z_i$ be a desingularization of $Z_i$.

For each $i$, the pullback of the harmonic metric
on the graded flat bundle induces a harmonic metric
$K_i$ on $Y_i$. The associated harmonic map
(see \cite[p.~16]{Simpson93Higgs})
\[\Phi_{K_i}:\widetilde{Y}_i\to\GL_N(\C)/\mathrm U(N)\]
is equivariant with respect to the monodromy
representation. Since the monodromy on
$\pi_1(Y_i)$ is trivial, this map descends to a
single-valued harmonic map
\[\Phi_{K_i}:Y_i\to\GL_N(\C)/\mathrm U(N).\]
As $Y_i$ is compact K\"ahler and
$\GL_N(\C)/\mathrm U(N)$ is a simply connected
symmetric space of nonpositive sectional curvature,
the squared distance from any fixed point is a subharmonic function when composed with $\Phi_{K_i}$. By the maximum principle,
$\Phi_{K_i}$ must be constant. Consequently, the pulled-back harmonic metric is parallel with respect to the graded flat connection, and we obtain
$$\nu_i^*D=d,\quad\nu_i^*D'=\partial,\quad \nu_i^*D''=\pbar.$$
On each $Y_i$, the \cref{eq: partial A k is zero} can be rewritten as $\partial (\nu_i^*A_k)=0$ for each $k$.

Next, we show $A_k'\coloneqq \nu_i^*A_k=0$ for all $k$. We prove this by induction on $k$. When $k=1$, $\partial A_1'=0$; also $d(A_1')=\nu^*DA_1=0$ due to flatness. Since the homology of $\nu_i^*\nabla$ is trivial on $Y_i$, for any loop $\gamma$ on $Y_i$, we have $\int_{\gamma}A_1'=0$. Thus we have function $u_1$ with $du_1=A_1'$, and $0=\partial A_1'=\partial \pbar u_1$. Since $u_1$ is pluriharmonic on $Y_i$ compact, the maximum principal forces $u_1$ to be a constant, thus $A_1'=0$. Now assume $A_p'=0$ for $p<k$, then 
$$d A_k'=-\sum_{p+q=k} A_p'\wedge A_q'=0.$$
The same argument for $A_1'=0$ gives that $A_k'=0$. In other words, for each $i$, $\nu_i^*A=0$ and $\nu_i^*\nabla=\nu_i^*D$.

It remains to show that loops in $Z$ passing through
the singular locus cannot produce additional monodromy. Indeed, we claim that $\nabla$ and $D$
have the same parallel transport along every
path in $Z$. The argument is quite similar to that of \cref{prop: nilpotent finiteness propagation}. Fix $z\in Z$, and choose a sufficiently small simply connected coordinate neighborhood $B\subset X$ of $z$. Let $e_\nabla$ and $e_D$ be parallel frames for $\nabla$ and $D$ on $B$, respectively. Write
$e_D=e_\nabla G,$ where $G:B\to\GL_N(\C)$ is smooth. Then
$$Ae_D=(D+A)e_D=\nabla e_D=\nabla(e_\nabla G)=e_\nabla\,dG.$$
Pulling back by $\nu_i$, we obtain from $\nu_i^*A=0$ that $d(G\circ\nu_i)=0$, which means $G\circ\nu_i$ is locally constant on $\nu_i^{-1}(B)$ for every $i$. Considering the surjective map $\nu=\bigsqcup_i \nu_i|_{\nu_i^{-1}
(B)}$, the local constancy of
$G\circ\nu$ implies that $G|_{Z\cap B}$
is locally constant.

Consequently, the parallel frames of
$\nabla$ and $D$ differ by a locally constant
matrix along $Z$. It follows that the two
connections have the same parallel transport
along every path in $Z$, including paths
passing through its singular locus. Since the monodromy of $D$ on $\pi_1(Z)$
is trivial by \cref{eq: ss trivial on Z}, we conclude that
\[
\rho\bigl(\operatorname{im}[
\pi_1(Z)\to\pi_1(X)]\bigr)=\{1\}.
\]
Notice that this is true if we take suitable finite covering at the beginning; returning to the original $X$, we conclude that $\rho(\operatorname{im}\pi_1(Z)\to\pi_1(X))$
is finite, which is the desired $\rho$-finiteness propagation property.
\end{proof}

\begin{remark}\label{rmk: why not use shafarevich map}
\begin{enumerate}
    \item If the Shafarevich morphism associated with $\rho$ is known to exist, \cref{thm: rho finiteness propagation linear} follows immediately from its defining property. However, the finiteness propagation property is itself an important ingredient in establishing the Shafarevich conjecture; see, for example, \cite[\S 2.2.6]{Eyssidieux04}. For this reason, we give a direct proof without appealing to the existence of Shafarevich morphisms. This will allow the author to give a new proof of the linear Shafarevich conjecture in a forthcoming paper.
    \item In \cite{Lasell-Ramachandran96}, representations over fields of positive characteristic are also considered. However, our proof relies essentially on Simpson's theory of harmonic bundles and the principle of two types for compact K\"ahler manifolds, which are specific to complex representations. Consequently, our method does not directly extend to representations over fields of positive characteristic. We leave this case for future study.
\end{enumerate}
\end{remark}

Combining Napier's criterion with
\cref{thm: rho finiteness propagation linear},
we obtain the following useful proposition, which
generalizes \cite[Lemma~4.4]{Liu23} in the reductive
case and \cite[Corollary~3.4]{Liu24} in the nilpotent
case. Since the proof relies on Napier's criterion,
the conclusion is restricted to compact K\"ahler surfaces.

\begin{proposition}\label{prop: Napier and Lasell-Ramachandran}
Let $X$ be a compact K\"ahler surface and $\rho: \pi_1(X)\to \GL_N(\C)$ be a linear representation. Denote the covering corresponding to $\rho$ as $X_\rho$. Let $\hat Y=X_\rho\xrightarrow{p} Y\xrightarrow{q} X$ a tower of (infinite) regular coverings of $X$, with $Y$ being holomorphically convex. Assume that the Cartan--Remmert reduction of $Y$ is of complex dimension two. Then $\hat{Y}$ is holomorphically convex.
\end{proposition}
\begin{proof}
By \cref{thm: Napier's criterion}, to show $X_\rho$ is holomorphically convex, we only need to show that there is no infinite chain contained in $X_\rho$.

Assume not, let $Z\subset X_\rho$ be an infinite chain. Denote the Cartan--Remmert reduction of $Y$ as $r:Y\to U$. Then $r\circ p(Z)$ is a single point, say $u\in U$. Then $r^{-1}(u)$ is a finite union of compact reduced irreducible curves, say $C=C_1\cup \cdots\cup C_n$. Let $C'$ be the (finite) union of compact reduced irreducible curves appearing in $p(Z)$, i.e., $p(Z)\subset C'$. Each component of $C'$ has a finite image under $\rho$ since it has a compact lifting to $\hat{ Y}=X_\rho$. By \cref{thm: rho finiteness propagation linear}, we have $\rho(\im(\pi_1(C')\to \pi_1(X)))$ is also finite; which contradicts that $Z\subseteq p^{-1}(C')$ is noncompact. Thus there is no infinite chain on $\hat{Y}$, therefore $\hat{Y}$ is holomorphically convex.
\end{proof}
\begin{remark}
The condition on Cartan--Remmert reduction can be removed as a consequence of our main theorem, see \cref{cor: linear lift}.
\end{remark}

\section{The holomorphic convexity of linear coverings}

In this section, we prove the main theorem:
\begin{theorem}\label{thm: linear cover}
Any linear covering of a compact K\"ahler surface without two ends is holomorphically convex.
\end{theorem}
Its proof occupies the following several sections \cref{subsec: initial reduction,subsec: Holomorphic fibration from Cartan--Remmert reduction,prop: splitting of RVHS,subsec: Local system from holomorphic fibration,subsec: Construction of plurisubharmonic exhaustion function,subsec: Case B}. We mention here a direct consequence of this theorem, which can be seen as a strength of \cref{prop: Napier and Lasell-Ramachandran}.

\begin{corollary}\label{cor: linear lift}
Let $X_2\to X_1\to X$ be a tower of infinite regular coverings over a compact K\"ahler surface $X$. If $X_1$ is holomorphically convex, and $\Gal(X_2/X)$ is a complex linear group, then $X_2$ is also holomorphically convex.
\end{corollary}
\begin{proof}
If $X_2$ does not have two ends, then \cref{thm: linear cover} implies its holomorphic convexity. If $X_2$ has two ends, then $\Gal(X_2/X)$ is virtually $\Z$. Note that any normal subgroup is $\Z$ is of finite index. Since $X_1$ is holomorphically convex, then $X_2$, as a finite covering of $X_1$, is also holomorphically convex.
\end{proof}

\begin{remark}\label{rmk: compare with Napier's criterion}
The preceding corollary may be viewed as a linear-covering analogue of Napier's criterion (\cref{thm: Napier's criterion}). Unlike Napier's criterion, our result imposes no restriction on the dimension of the Cartan--Remmert reduction of $X_1$. In particular, it applies when this reduction is one-dimensional. The additional hypothesis is that the total Galois group $\Gal(X_2/X)$ is complex linear, with $X$ a compact K\"ahler surface.
\end{remark}

The second application is that, along with the one-endedness of infinite K\"ahler groups (see \cite{Gromov89,ABR92}), we get another proof of the linear Shafarevich theorem (for smooth projective case, see \cite{EKPR12}; for compact K\"ahler case, see \cite{CCE15}) in dimension two:
\begin{corollary}[Linear Shafarevich Theorem for dimension two]
Let $X$ be a compact K\"ahler surface, and assume that $\pi_1(X)$ is linear in the sense that $\pi_1(X)\hookrightarrow \GL_N(\C)$ for some $N$ fixed, then the universal covering of $X$ is holomorphically convex.
\end{corollary}

\subsection{Initial reduction}\label{subsec: initial reduction}
Denote $X$ to be a compact K\"ahler surface, $\Gamma=\pi_1(X)$, and $\rho: \Gamma\to \GL_N(\C)$ be a linear representation. If $\im(\rho)$ is finite, then $X_\rho$ is compact, hence holomorphically convex.  Moreover, by Selberg's lemma \cite[Theorem~7.116]{DrutuKapovich18}, any finitely generated subgroup of $\GL_N(F)$, where $F$ is a field of characteristic zero, contains a torsion-free subgroup of finite index. We can apply this to $\rho(\Gamma)$; up to taking a finite \'etale covering $X'$ of $X$, we can assume that $\rho: \Gamma\to \GL_N(\C)$ has torsion-free image. Note that the number ends is a quasi-isometry invariant (\cite[Lemma~9.5]{DrutuKapovich18}), thus this operation does not change the restrictions on number of ends, for some infinite covering of $X$ or as $X'$. In particular, the assumption that $X_\rho$
does not have two ends is preserved under this
\textit{finite-index reduction}.

\textit{Convention:} From now on, we assume that $\rho:\Gamma\to \GL_N(\C)$ has an infinite, torsion-free image, denoted as $D$. We can apply the finite-index reduction whenever needed, which does not change either the restriction on the number of ends of the covering, or the final conclusion on holomorphic convexity of the corresponding coverings.

Recall that every connected complex linear algebraic
group $G$ has a unipotent radical $R_u(G)$, which is
its maximal connected normal unipotent subgroup.
Moreover, we have an exact sequence
\[1\to R_u(G)\to G\to G^{\mathrm{red}}\to 1,\]
where $G^{\mathrm{red}}=G/R_u(G)$ is reductive
(see \cite[\S~11]{Borel91}). By Levi decomposition theorem, the above exact sequence admits a splitting, i.e., there exists a reductive algebraic subgroup $L$ of $G$ such that
$$G=L\ltimes R_u(G),\quad L\cong G^\red.$$

Take $\sigma=\rho^\mathrm{ss}$ to be the semisimplification of $\rho$, and write $E=\sigma(\Gamma)$. The representation $\sigma$ is the composition $\Gamma\xrightarrow{\rho} G\to G^\red\cong G/R_u(G)$ and consequently $\overline{E}^\Zar\cong G^\red$.

If $E$ is finite, then $G^\red$ is finite; also, we have $G^\red$ is connected since $G$ is connected. Thus $G^\red=\{1\}$ and $D$ lies in the unipotent radical $R_u(G)$. Thus $D$ is torsion-free nilpotent, and we can apply \cref{thm: nilp cover} to conclude that $X_\rho$ is holomorphically convex.

Now suppose that $E$ is infinite. Note that the assumption that $D$ does not have two ends does not necessarily impose the same restriction on $E$. We therefore distinguish the following two cases:
\begin{enumerate}[label=(\Alph*)]
    \item \label{it: E does not have two ends} $E$ does not have two ends;
    \item \label{it: E has two ends}$E$ has two ends, i.e., $E$ is virtually $\Z$ (\cite[Proposition~9.23]{DrutuKapovich18}).
\end{enumerate}
The proof under condition \ref{it: E does not have two ends} will be given in \cref{subsec: Holomorphic fibration from Cartan--Remmert reduction,subsec: Splitting of real local system,subsec: Local system from holomorphic fibration,subsec: Construction of plurisubharmonic exhaustion function}; and the proof under condition \ref{it: E has two ends} will be given in \cref{subsec: Case B}.

\subsection{Holomorphic fibration from Cartan--Remmert reduction}\label{subsec: Holomorphic fibration from Cartan--Remmert reduction}
In this section and the next, we deal with the Case \ref{it: E does not have two ends}. Now $\sigma: \Gamma\to G^\red$ does not have two ends, and we can apply \cref{thm: reductive cover} to conclude that $X_\sigma$ is holomorphically convex. Consider the tower of coverings:
$$X_\rho\to X_\sigma\to X.$$
If the Cartan--Remmert reduction of $X_\sigma$ has complex dimension two, we can apply \cref{prop: Napier and Lasell-Ramachandran} to deduce that $X_\rho$ is holomorphically convex.

Next, we consider the case where the Cartan--Remmert
reduction of $X_\sigma$ has complex dimension one,
say $r:X_\sigma\to C_0$. By the functorial property of the Cartan--Remmert reduction, the action of the deck group $E$ on $X_\sigma$ induces a holomorphic action on $C_0$, making $r$ equivariant under $E$-action. Taking the quotient by this action, we obtain a holomorphic fibration
$$f:X\to C:=C_0/E.$$
Noting that $r$ is proper, by the same argument used in \cite[\S~3.2]{Liu24}, up to taking a finite cover, we can assume that $E\to \mathrm{Aut}(C_0)$ is faithful, and $C$ is a compact Riemann surface.

Consider the associated short exact sequence 
$$1\to N\to \Gamma\xrightarrow{f_*^\orb}Q\coloneqq \pi_1(C)^\orb\to 1,$$
with $N$ the image in $\Gamma$ of the fundamental group of a generic fiber of $f$, and is thus finitely generated. By construction, $\sigma(N)\le E$ is finite; since $E$ is linear, by taking a finite cover of $X$, we can assume that $\sigma(N)$ is trivial. This means that $\rho|_N$ has image in the unipotenet Lie group $U=R_u(G)$; in particular, $\rho(N)$ is torsion free and nilpotent.

Let $C'$ be a finite ramified covering of $C$ which is torsion-free, and $X'$ be the normalization of $X\times_{C} C'$, with fundamental group $\Gamma'\le \Gamma$ of finite index and $X'\to X$ is finite \'etale. Up to taking finite coverings for both $C$ and $X$, we can assume from now on that $f$ has no multiple fiber, $g(C)\ge 1$, and
\begin{equation}\label{eq: ses of hol fibration}
1\to N\to \Gamma\to Q=\pi_1(C)\to 1.
\end{equation}
If for the linear representation $\rho$, $\rho(\Gamma)/\rho(N)$ is finite, then $\rho$ is virtually nilpotent and we can apply \cref{thm: nilp cover} to show $X_\rho$ is holomorphically convex. 

Now we are reduced to prove the following proposition:
\begin{proposition}\label{prop: for cartan reduction of dim one}
Let $X$ be a compact K\"ahler surface, and $f: X\to C$ be a holomorphic fibration with no multiple fiber and $g(C)\ge 1$. Denote the associated short exact sequence as:
$$1\to N\to \Gamma\coloneqq \pi_1(X)\to Q\coloneqq\pi_1(C)\to 1.$$
Let $\rho$ be a linear representation of $\Gamma$ such that $\rho|_N$ is torsion-free nilpotent and infinite, and $\rho(\Gamma)/\rho(N)$ is infinite. Then $X_\rho$ is holomorphically convex.
\end{proposition}

Note that here we assume additionally that $\rho(N)$ is infinite. If $\rho(N)$ is finite, since it is torsion-free, we have $\rho(N)$ is trivial. Then $X_\rho$ admits a proper map onto an open Riemann surface $C_\rho$, which is Stein. Thus $X_\rho$ is holomorphically convex. From now on, we assume $\rho(N)$ is infinite. The proof of \cref{prop: for cartan reduction of dim one} occupies \cref{subsec: Splitting of real local system} and \cref{subsec: Local system from holomorphic fibration}.

\subsection{Splitting of real local system}\label{subsec: Splitting of real local system}
Consider $f: X\to C$ a holomorphic fibration with no multiple fiber. Let $C^\reg$ be the set of regular values of $f$ and denote $f^\reg:X^\reg=f^{-1}(C^\reg)\to C^\reg$. We have the following polarized real variation of Hodge structure of weight $-1$:
\begin{equation}\label{eq: BBH}
\BBH_\R\coloneqq (R^1f_*^\reg \underline{\R})^\vee\cong H_1(F_t;\R).
\end{equation}
It has Hodge type $(-1,0)$ and $(0,-1)$.

Now consider its quotient real local system on $C^\reg$:
$$\pi:\BBH_\R\twoheadrightarrow \V_\R.$$
Throughout this subsection, we write
$\BBH=\BBH_\R$ and $\V=\V_\R$ for the underlying
real local systems, and denote their complexifications
by $\BBH_\C$ and $\V_\C$, respectively.

Due to $\BBH$ comes from a real variation of Hodge structures, by Deligne's theorem (\cite[Th\'eor\`eme~4.2.6]{Deligne71II}), the monodromy representation of $\pi_1(C^\reg;c_0)\to \GL(\BBH_{c_0})$ is semisimple. Write $\BBH=\ker(\pi)\oplus \BBH'$, then $\BBH'\cong \V$. We shall henceforth identify $\V$ with $\BBH'$. In particular, $\V|_{C^\reg}$ is also a semisimple real local system. Since $\BBH$ and $\V$ are both flat, we have that
$$\nabla^\End(\pi)=0.$$

Apply Deligne's theorem of fixed part (\cite[Corollaire~4.1.2]{Deligne71II}, or see \cite[Theorem~7.22]{Schmid73}) to the weight-zero real variation of Hodge structure $\End(\BBH)$, we get each Hodge $(p,q)$-component of $\pi_\C$, say
$$\pi_\C=\pi_{-1,1}+\pi_{0,0}+ \pi_{1,-1}$$
is also flat.

Let $Q$ be the polariziation on $\BBH$, and $h$ denote the Hodge structure defined by $Q$, say $h(u,v)=Q(Cu,\bar v)$, where $C$ is the Weil operator. Now consider $\pi_{-1,1}:\BBH_\C\to \BBH_\C$, and denote its image as $\W$. Since both $\pi_{-1,1}$ and $\BBH_\C$ are flat, we know $\W$ is a flat complex sub local system of $\BBH_\C$, and $\W\subset \BBH^{-1,0}$. In conclusion, the nonzero part of $\pi_{-1,1}$ is:
$$\pi_{-1,1}: \BBH^{0,-1}\to \BBH^{-1,0}.$$
Now $h|_{\W}$ is a flat positive definite Hermitian metric, hence $\W$ is a unitary local system. Similarly, we show the image of $\pi_{1,-1}: \BBH^{-1,0}\to \BBH^{0,-1}$ is also a unitary complex local system.

For $\BBH$ semisimple, we decompose it into irreducible components; then we collect all the unitary irreducible component and non-unitary one respectively to get
$$\BBH=\BBH_\un\oplus \BBH_\nonu.$$
Similarly, $\V=\V_\un\oplus \V_\nonu$, with $\V_\un=\V\cap \BBH_\un$ and $\V_\nonu=\V\cap\BBH_\nonu$. By \cite[Corollaire~4.2.8(ii)]{Deligne71II}, the center $A$ of $\End(\BBH)$ is of type $(0,0)$; apply this to the natural projection $p_{\nonu}:\BBH\to \BBH_\nonu$ which is central in $\End_{\mathrm{flat}}(\BBH)$, we have $p_\nonu$ is of type $(0,0)$. Thus $\BBH_\nonu$ is a sub-variation of Hodge structure. A similar argument applies to $\BBH_\un$.

Form the above discussion, taking any irreducible component $\BBH_i\subset \BBH_\un$, it cannot be mapped by $\pi_\C$ into $(\V_\nonu)_\C$, simply due to Schur's lemma; while for $\BBH_i\subset \BBH_\nonu$, $\pi_{-1,1}+\pi_{1,-1}$ maps $(\BBH_i)_\C$ into $(\V_\un)_\C$, hence its projection into $(\V_\nonu)_\C$ is zero and $$\pi_{\C,\nonu}:\BBH_\C\xrightarrow{\pi_\C} \V_\C\to (\V_\nonu)_\C$$
is a morphism of variation of Hodge structures; thus $\V_\nonu$ is a polarized variation of Hodge structure of pure weight $-1$.

The statement for real polarized variation of Hodge structures (abbreviated as $\R$-VHS from now on) is obtained as a consequence, i.e.,
\begin{proposition}\label{prop: splitting of RVHS}
Let $\BBH\twoheadrightarrow \V$ be a quotient of real local systems. For the decomposition $\V=\V_\un\oplus \V_\nonu$ into unitary and non-unitary components, the natural projection $\BBH\to \V_\nonu$ is a morphism of $\R$-VHS's; therefore, $\V_\nonu$ is a $\R$-VHS of pure weight $-1$.
\end{proposition}

We now consider the extension of the VHS from $C^\reg$ to $C$, or locally, its extension across the origin of a punctured disk. This follows from nilpotent orbit theorem \cite[(4.9)]{Schmid73} (or see \cite{Griffiths70III}). However, our situation is
considerably simpler, since we only need the case where the underlying real local system $\V$ extends to $C$. In particular, its local monodromy around each point of $C\setminus C^\reg$ is trivial, and the same holds for $\V_\nonu$. We therefore choose to give a direct proof here.
\begin{proposition}\label{prop: extension of RVHS}
With notation as in \cref{prop: splitting of RVHS}, if $\V$ is the restriction to $C^\reg$ of a local system defined on $C$, then the $\R$-VHS on $\V_\nonu$ can be extended to $C$.
\end{proposition}
\begin{proof}
This is a local problem, so it suffices to work on a punctured disk $\Delta^*$. Suppose that the underlying real local system $\V$ is defined on $\Delta$. We wish to extend the polarized real VHS on the direct summand
$\V_\nonu\subseteq\V|_{\Delta^*}$ across the
origin.
This is a local problem, and we only need to consider $\Delta^*$ a punctured disk, $\V$ defined on $\Delta$, and extend the non-unitary component $\V_\nonu$ across the origin. Since $\V$ has trivial monodromy, so is $\V_\nonu$.

Thus the period map $\Phi: \Delta^*\to \mathfrak{H}$ is single-valued and takes value in the Siegel upper half plane, since it is of pure weight $-1$. Via Harish--Chandra realization, we get the following model, which is a bounded symmetric domain of type III:
$$\mathfrak{D}_g=\{Z\in M_{g\times g}(\C): Z^t=Z,I_g-Z^*Z>0\},$$
where $2g=\dim_\R \V_\nonu$.

Since the holomorphic map $\Phi$ is bounded near 0, by removable singularity theorem, it extends holomorphically across the origin to get
$$\bar\Phi: \Delta\to \overline{\mathfrak D_g}.$$
We are left to show the boundary of $\overline{\mathfrak D_g}$ is not attained by $\bar \Phi$. Assume not, we can find $v\in \C^g$ such that $\norm{\bar\Phi(0)(v)}=1$. Consider the holomorphic function $f: \Delta\to \C$ defined by
$$f:z\mapsto \langle \bar\Phi(z)v,u\rangle$$
where $u=\bar \Phi(0)v$. Then $f(z)< 1$ for $z\ne 0$ and $f(0)=1$, which contradicts the maximum principal. Thus we have
$$\bar \Phi: \Delta\to \mathfrak D_g,$$
i.e., the $\R$-VHS on $\V_\nonu$ extends across the origin.
\end{proof}

\begin{remark}
The underlying reason for the above to hold is that the period domain is a Hermitian symmetric space of noncompact type, or equivalently a bounded domain under the Harish-Chandra realization; for classical domains, this is due to \'E. Cartan.
\end{remark}

\subsection{Local system arising from holomorphic fibration}\label{subsec: Local system from holomorphic fibration}

Now, we apply the results of previous section to a particular quotient of the $\R$-VHS associated to the holomorphic fibration $f:X\to C$. It is similar to \cite{Liu24} for the nilpotent acse, while the argumenet is complicated by the fact that in the nilpotnet case we can work with $N/[N,D]$ such that the $Q$-action there is trvial; and the fact that $D$ is nilpotent ensures that $N/[N,D]$ is infinite. While here in the more general linear case, this quotient can be trivial, and we choose to work on the larger quotient $N_\ab=N/[N,N]$ instead.

We briefly recall the notation and the conditions: now $D=\rho(\Gamma)$ is torsion-free infinite. Recall that, by the discussion below \cref{prop: for cartan reduction of dim one}, we now assume $\rho(N)$ is infinite. Let $M=\rho(N)_\ab/\mathrm{Tor}\cong \Z^r$, $r\ge1$ be the maximal torsion-free abelian quotient of $\rho(N)$, and consider $V=M\otimes_\Z \R\cong \R^r$ be a vector space. Other than considering the short exact sequence \cref{eq: ses of hol fibration} associated to the holomorphic fibration, we also
need
$$1\to K\to \rho(N)\to M\to 1.$$
Due to $K$ is a characteristic subgroup of $\rho(N)$ and $\rho(N)\trianglelefteq D$ normal, we know $K$ is a normal subgroup of $D$. 

Consider the conjugation action of $D=\rho(\Gamma)$ on $M$ or $V$. Since the $\rho(N)$-action is trivial there, the action factors through $D/\rho(N)$ with $Q=\pi_1(C)$. Then we get a real local system $\V$ on $C$, with fiber given by $V$ and the monodromy 
\begin{equation}
T_Q:Q\to \GL(V)
\end{equation}
is induced by the conjugation action of $D$. The quotient map $\pi_1(F_0)\twoheadrightarrow N\twoheadrightarrow  \rho(N)\twoheadrightarrow M$, where $F_0$ is a regular fiber of $f$, factors through
\begin{equation}\label{eq: restricted to fiber is a quotient}
H_1(F_0;\R)\twoheadrightarrow V.
\end{equation}
This is a fiber-wise quotient; while by construction, it is monodromy action equivariant, thus defines a quotient of real local systems
$$\BBH\twoheadrightarrow \V$$
which is exactly the setting of \cref{subsec: Splitting of real local system}.

From \cref{eq: ses of hol fibration}, we have the
following Lyndon--Hochschild--Serre spectral sequence:
\begin{equation}\label{eq: LHS les}
\cdots\to H^1(\Gamma;V)\to H^1(N;V)^Q\to H^2(Q;V)\to H^2(\Gamma;V)\to \cdots
\end{equation}
where $V$ is regarded as a $\Gamma$-module via
the monodromy representation of $\V$ which factors through $Q$, say
\begin{equation}\label{eq: monodromy on X}
T:\Gamma\to Q\xrightarrow{T_Q} \GL(V).
\end{equation}
Note that $V$ is seen as a trivial $N$-modula, and $H^1(N;V)\cong \Hom(N;V)$. We claim that $H^2(Q;V)\to H^2(\Gamma;V)$ is injective. Indeed, due to $\V$ is semisimple, we have $V=V^Q\oplus V'$. By the Poinca\'e duality on $C$,
$$H^2(Q;V')\cong H^2(C;\V')\cong H_0(C;\V')\cong (V')_Q=0.$$
and $H^2(Q;V)\cong H^2(Q;V^Q)$. On the trivial real local system $\V^Q$, it is well-known that $H^2(Q;\R)\to H^2(\Gamma;\R)$ is injective, see for example \cite[Lemma 2.4]{Campana95}. From the Lyndon--Hochschild--Serre spectral sequence \cref{eq: LHS les}, we know
\begin{equation}
H^1(\Gamma;V)\to \Hom(N;V)^Q
\end{equation}
is surjective; or equivalently 
\begin{equation}\label{eq: surjectivity}
H^1(X;f^*\V)\twoheadrightarrow \Hom(N;V)^Q.
\end{equation}

Consider the following element in $\Hom(N;V)$:
\begin{equation}\label{eq: varphi}
\varphi: N\xrightarrow{\rho} \rho(N)\twoheadrightarrow M \hookrightarrow V.
\end{equation}
Recall that, for any $q\in Q$, $n\in N$, and $\psi\in \Hom(N;V)$, the induced $Q$ action on $\Hom(N;V)$ is 
$$(q.\psi)(n)\coloneqq T(q)\psi(q^{-1}nq).$$
Then $\varphi$ invariant under $Q$-action: by construction
$$\varphi(qnq^{-1})=T(q)\varphi(n)\implies q.\varphi=\varphi.$$
By \cref{eq: surjectivity}, we can lift $\varphi$ to some 
$c\in H^1(\Gamma;V)\cong H^1(X;\V)$. In other words, we have $c:\Gamma\to V$ such that
\begin{itemize}
    \item for any $\gamma_1,\gamma_2\in \Gamma$, $c(\gamma_1\gamma_2)=c(\gamma_1)+T(\gamma_1)c(\gamma_2)$, with $T$ defined in \cref{eq: monodromy on X};
    \item for any $n\in N$, $c(n)=\varphi(n)$ defined in \cref{eq: varphi}.
\end{itemize}

With the splitting given in \cref{subsec: Splitting of real local system}, we have $V_\C=V_\un\oplus V_\nonu$. Compose $c: \Gamma\to V\subset V_\C$ with the two natural projections, we obtain
\begin{equation}\label{eq: c un and c nonu}
c_\un: \Gamma\xrightarrow{c} V\twoheadrightarrow V_\un;\quad c_\nonu: \Gamma\xrightarrow{c} V\twoheadrightarrow V_\nonu.
\end{equation}
These are two cocycles corresponding to 
\begin{equation}\label{eq: transform on un and nonu}
T_\un: \Gamma\to Q\to \GL(V_\un), \quad\text{and}\quad T_\nonu: \Gamma\to Q\to \GL(V_\nonu).
\end{equation}
In other words, $c_\un\in H^1(X;f^*\V_\un), c_\nonu\in H^1(X;f^*\V_\nonu)$. Restricted to a smooth fiber, we obtain group homomorphisms:
$$\varphi_\un: N\to V_\un,\quad \varphi_\nonu: N\to V_\nonu.$$

The unitary monodromy representation $T_\un$ defines a flat Hermitian holomorphic vector bundle over $X$, with metric $h$. The flat connection $\nabla$ is also the Chern connection with respect to $h$; by the Bochner--Kodaira--Nakano identity (\cite[\S~VII.1]{Demailly12}) and the curvature is zero, we get
$$\Delta''_\nabla=\Delta'_\nabla.$$
The usual K\"ahler identities now holds with coefficients in the unitary local systems. We can now take a harmonic representation $\alpha_\un$ of $c_\un$; and a standard argument via K\"ahler identities shows that $\alpha_\un$ satisfies $D''_\nabla\alpha_\un=D'_\nabla\alpha_\un=0$. By going to the universal covering of $X$, say $\pi: \widetilde{X}\to X$, we have a $\V_\un$-valued primitive $F_\un$ such that $D_\nabla F_\un=\widetilde{\alpha}_\un\coloneqq\pi^*\alpha_\un$, then 
$$\partial\pbar F_\un=\partial \widetilde{\alpha}^{0,1}_\un=\pi^*D_\nabla'\alpha_u^{0,1}=0,$$
i.e., the $\V_\un$-valued primitive $F_\un$ on the universal covering is pluriharmonic. With a flat frame of $\V_\un$ chosen, each component of $F_\un$ is a pluriharmonic function.

For the non-unitary part $\V_\nonu$, by \cref{prop: splitting of RVHS}, it underlies an $\R$-VHS of pure weight $-1$ on $C^\reg$; and by \cref{prop: extension of RVHS}, it extends to $C$. Consequently, its pullback $f^*\V_\nonu$ is an $\R$-VHS of pure weight $-1$ on $X$. Apply Deligne's Hodge theory with coefficients in an $\R$-VHS (see \cite[Theorem~2.9]{Zucker79}; or, more generally, in a harmonic bundle, see \cite[\S~2]{Simpson93Higgs}), the $H^1(X;f^*\V_\nonu)$ carries a pure real Hodge structure of weight 0. 

Now consider the a more specific element $c_\nonu$ in $H^1(X;f^*\V_\nonu)$, whose restriction to a smooth fiber is $\varphi_\nonu$. Recall from \cref{prop: splitting of RVHS} and \cref{eq: restricted to fiber is a quotient}, the quotient
$$\varphi_\nonu: H_1(F_0;\R)\twoheadrightarrow V\to V_\nonu$$
is a morphism of real Hodge structures of weight $-1$; thus under natural isomorphism 
$$H^1(F_0;\V_\nonu)\cong \Hom(H_1
(F_0;\R),V_\nonu),$$
$\varphi_\nonu$ is of Hodge type $(0,0)$. By functoriality of Hodge structure with coefficients in an $\R$-VHS (for more general harmonic bundle, see \cite[p.~13-14]{Simpson93Higgs}), the inclusion of a regular fiber $i:F_0\hookrightarrow X$ induces a morphism of real Hodge structures:
$$i^*: H^1(X;f^*\V_\nonu)\to H^1(F_0;i^*f^*\V_\nonu)\cong H^1(F_0;\R)\otimes V_\nonu.$$
Thus $i^*c_\nonu^{-1,1}=i^*c_\nonu^{1,-1}=0$ and $i^*c_\nonu^{0,0}=\varphi_\nonu$. Denote $c_\nonu'$ to be the $(0,0)$-component of $c_\nonu$, then $i^*(c_\nonu')= \varphi_\nonu$. 

Decompose $c_\nonu'=\alpha^{1,0}+\alpha^{0,1}$ with respect to the following:
$$H^1(X;f^*\V_\nonu)^{0,0}=A^{1,0}(X;f^*\V_\nonu^{-1,0})\oplus A^{0,1}(X;f^*\V_\nonu^{0,-1}).$$
Now we imitate the construction of Hain's Higher Albanese map (see \cite{Hain85}, \cite[\S~5]{HainZucker87} and \cite{Hain87}) where they modulo ``one-half'' of the target to make the Higher Albanese map holomorphic. Let $D$ be the flat connection associated with the $\R$-VHS $\V_\nonu$ pulled-back from $C$ to $X$ (see \cite[\S~2]{Simpson93Higgs} for more general harmonic bundle setting). Denote $F^\bullet$ to be the natural Hodge filtration on $\V_\nonu\otimes_\R\mathcal O_C$, and let
\begin{equation}\label{eq: projection modulo one half}
q: \V_\nonu\otimes_\R \mathcal{O}_C\to E\coloneqq (\V_\nonu\otimes_\R \mathcal{O}_C)/F^0(\V_\nonu\otimes_\R \mathcal{O}_C). 
\end{equation}
to be the natural holomorphic quotient between holomorphic vector bundles on $C$.

For the primitive $F_\nonu$ of $c_\nonu'$ on the universal covering, i.e., $DF_\nonu= \pi^*c_\nonu'$, we have
$$\pbar_E(qF_\nonu)=q(D^{0,1}F_\nonu)=q(\pi^*\alpha^{0,1})=0.$$
This means that $qF_\nonu: \widetilde{X}\to E$ is holomorphic. Strictly speaking, here $q$ means the analogous projection on $f^*\V_\nonu\otimes_\R f^*\mathcal{O}_C$.

We summarize the constructions of primitives in the two cases:
\begin{proposition}\label{prop: primitive}
Under the above notation, we have
\begin{enumerate}
    \item For the unitary case, there exists a $\V_\un$-valued pluriharmonic primitive $F_\un$ of $\pi^*\alpha_\un$;
    \item For the non-unitary case, it underlies a $\R$-VHS of weight $-1$ with associated flat connection $D$. There exists a $\V_\nonu$-valued primitive $F_\nonu$ on $\widetilde{X}$ such that $qF_\nonu$ is holomorphic section of $f^*E$, with $q$ the natural projection onto $E$ defined in \cref{eq: projection modulo one half}.
\end{enumerate}
\end{proposition}

\subsection{Construction of a plurisubharmonic exhaustion function}\label{subsec: Construction of plurisubharmonic exhaustion function}

Denote $\rho_1: \Gamma\twoheadrightarrow D\twoheadrightarrow D/\rho(N)$, then 
$$\Gamma/\ker(\rho_1)\cong D/\rho(N).$$
Denote $Q_1=f_*(\ker(\rho_1))\cong \ker(\rho_1)/\ker(\rho_1)\cap N\trianglelefteq Q$, then 
$$Q/Q_1\cong \frac{\Gamma/N}{\ker(\rho_1)N/N}\cong {D/\rho(N)}.$$
Let $C_1$ be the regular covering of $C$ corresponding to $Q_1$, and take $X_1$ to be the normalization of $X\times_{C}C_1$. Let $L=\ker(\rho(N)\to M)$ and denote $X_2$ to be the cover corresponding to $\rho_2:\Gamma\xrightarrow{\rho} D\to D/L$. Observe that \begin{equation}\label{eq: ker of rho2}
\ker(\rho_2)=(\ker(\rho_2)\cap N)\ker(\rho).
\end{equation} Indeed, since $L\subset \rho(N)$, $\ker(\rho_2)=\rho^{-1}(L)$.  For any $\gamma\in \ker(\rho_2)$, we can find $n\in N$ such that $\rho(\gamma)=\rho(n)$, then $n\in \ker(\rho_2)\cap N$ and $n^{-1}\gamma\in \ker(\rho)$. Therefore, $\gamma\in (\ker(\rho_2)\cap N)\ker(\rho)$; the inverse inclusion is obvious. Apply $f_*$ to \cref{eq: ker of rho2}, we get
$$f_*(\ker(\rho_2)=f_*(\ker(\rho))=f_*(\ker(\rho)N)=f_*(\ker(\rho_1))=Q_1.$$

We have the following diagram on the coverings:

\begin{figure}
    \centering
    \begin{tikzcd}
\widetilde{X}\ar[rr,"\Gal=\ker(\rho)"]\ar[dd,"\widetilde{f}"]&&X_\rho\ar[rr,"{\Gal=L}"]&&X_2\ar[rr,"\Gal=M","p_{21}"']\ar[ddrr,"\phi"']&&X_1\ar[rr,"\Gal=D/\rho(N)"]\ar[dd,"f_1"] && X\ar[dd,"f"]\\
\\
\widetilde{C}_1=\widetilde{C}\ar[rrrrrr]&&&&&&C_1\ar[rr,"\Gal=Q/Q_1"] && C
\end{tikzcd}
    \caption{Tower of coverings}
    \label{fig: coverings}
\end{figure}

The map $f_1:X_1\to C_1$ is proper by construction. 
Fix a flat frame and a base point $x_0\in \widetilde{X}$ Let
$$F\coloneqq (F_\un,F_\nonu): \widetilde{X}\to (\V_\un,\V_\nonu)=\V$$
be the primitives constructed in\cref{prop: primitive}, normalized such that $F(x_0)=0$. Recall from \cref{eq: monodromy on X,eq: transform on un and nonu}, for any $\gamma\in \pi_1(X)$ and $x\in \widetilde{X}$, we have
$$F(\gamma.x)=T(\gamma)F(x)+c'(\gamma)$$
where $c'$ is a lift of $\varphi$ defined in \cref{eq: varphi}, i.e., $c'|_N=\varphi$. For any $\gamma\in \ker(\rho_2)$, we have $T(\gamma)=\id$, i.e., $c'|_{\ker(\rho_2)}\in \Hom(\ker(\rho_2),f^*V)$; moreover, if $\gamma\in \ker(\rho_2)\cap N$, we have $c'(\gamma)=\varphi(\gamma)=0$. These two facts and $f_*(\ker(\rho_2))=Q_1$ imply that $c'|_{\ker(\rho_2)}$ is the pull-back of a $V$-valued group homomorphism on $C_1$, say
\begin{equation}\label{eq: c' restricted to ker rho2 factor}
c'|_{\ker(\rho_2)}=\eta\circ f_*:\ker(\rho_2)\to Q_1\to V;\quad \text{for }\eta\in H^1(C_1;\V)\cong \Hom(\pi_1(C_1);V).
\end{equation}

Now we split into unitary and non-unitary parts for $\eta$:
$$\eta_\un: \pi_1(C_1)\to V_\C\to V_\un;\quad \eta_\nonu: \pi_1(C_1)\to V_\C\to V_\nonu.$$
\begin{itemize}
    \item \textbf{(Unitary part):} For $C_1$ an open Riemann surface, consider its holomorphic de Rham complex:
    $$0\to \C\to \mathcal{O}_{C_1}\to \Omega_{C_1}^1\to 0$$
    Then we have 
    $$\cdots\to H^0(C_1,\Omega_{C_1}^1)\xrightarrow{\delta} H^1(C_1,\C)\to H^1(C_1,\mathcal{O}_{C_1})\to  \cdots$$
    Since the open Riemann surfaces $C_1$ is Stein by the Behnke--Stein Theorem, using Cartan's Theorem B, we know $H^1(C_1,\mathcal{O}_{C_1})=0$, hence $\delta$ is surjective. Since $Q_1=f_*(\ker(\rho_1))$, for any $q\in Q_1$, take $\gamma\in \ker(\rho_1)$ such that $f_*(\gamma)=q$, then $\rho(\gamma)\in \rho(N)$, which acts trivially on $M$ and $V$; therefore
    $$H^1(C_1;\V_\un|_{C_1})\cong H^1(C_1;\C)\otimes V_\un.$$
    By the surjectivity of $\delta$, we may choose a $V_\un$-valued
holomorphic one-form $\omega$ on $C_1$ whose period homomorphism
is $\eta_\un$. Let $\pi_C:\widetilde C_1\to C_1$ be the universal
covering, and let $h:\widetilde C_1\to V_\un$ be a holomorphic
primitive of $\pi_C^*\omega$. Set $b=\operatorname{Re}h$, where
the real part is taken with respect to the real form $V_\un^\R$.
Since $\eta_\un$ takes values in $V_\un^\R$, we have
\[
b(\beta z)-b(z)
=\operatorname{Re}\bigl(h(\beta z)-h(z)\bigr)
=\eta_\un(\beta)
\qquad (\beta\in Q_1,\ z\in\widetilde C_1).
\]

    Let $\alpha_\un$ be the real harmonic representative of the class $[c_\un]\in H^1(X;f^*\V_\un)$ defined in
    \cref{eq: c un and c nonu}. By \cref{prop: primitive}(a), the primitive $F_\un$ of $\pi^*\alpha_\un$ on $\pi:\widetilde X\to X$, normalized by $F_\un(x_0)=0$ in a real flat frame, is $V_\un^\R$-valued and pluriharmonic.   Writing $\widetilde f:\widetilde X\to\widetilde C_1$ for the induced map
    of universal coverings, define
    $$U=F_\un-b\circ\widetilde f=F_\un-\operatorname{Re}(h\circ\widetilde f):\widetilde X\longrightarrow V_\un^\R\cong\R^s.$$
    It is pluriharmonic; besides, for any $\gamma\in \ker(\rho_2)$ and $x\in \widetilde{X}$, $T(\gamma)$ is identity and
    \begin{align*}
    U(\gamma.x)=&F_u(\gamma.x)-h(f_*\gamma.\widetilde{f}(x))\\
    =&F_\un(x)+c'_\un(\gamma)-(h(\widetilde{f}(x))+\eta_\un(f_*\gamma)) \\
    =& F_\un(x)+c'_\un(\gamma)-(h(\widetilde{f}(x))+c'_\un(\gamma))\quad \text{(use \cref{eq: c' restricted to ker rho2 factor})}\\
    =&U(x).
    \end{align*}
    This means that $U$ descend to $X_2$, which we still denote as $U:X_2\to V_\un$.
    
    \item \textbf{(Non-unitary part):} For $E$ a holomorphic vector bundle defined in \cref{eq: projection modulo one half}, its pull back $E_1$ to the open Riemann surface $C_1$ is holomorphically trivial (see, for example, \cite[Theorem~30.4]{Forster}). Fix a global holomorphic frame of $E_1$. Denote $r=\mathrm{rank}_\C E_1$, and consider the pull-back of $q$ (see \cref{eq: projection modulo one half}) to $E_1$:
    $$q_1: \V_\nonu\otimes_\R\mathcal{O}_{C_1}\cong C_1\times V_\nonu\to E_1\cong C_1\times \C^r.$$
    under this frame. With $z\in C_1$ fixed, we write $q_{1,z}: V_\nonu\to \C^r$. For the vector-valued holomorphic function $qF_\nonu$ constructed in \cref{prop: primitive}(b). For any $\gamma\in \ker(\rho_2)$ and $x\in \widetilde{X}$, we have
    $$qF_\nonu(\gamma.x)=qF_\nonu(x)+q_1(\eta_\nonu(f_*\gamma))$$
    As in the unitary case above, we can find a holomorphic primitive $W$ on the universal covering $\widetilde{C}_1$ such that for any $\beta\in Q_1$ and $z\in \widetilde{C}_1$, we have 
    $$W(\beta z)=W(z)+\eta_\nonu(\beta).$$
    Define $w(z)=q_{1,\pi(z)}W(z)\in \C^r$, where $\pi: \widetilde{C}_1\to C_1$, then $w$ is holomorphic on $\widetilde{C}_1$ and 
    $$w(\beta z)=w(z)+q_{1,\pi(z)}(\eta_\nonu(\beta)).$$
    Now, for any $\gamma\in \ker(\rho_2)$ and $x\in \widetilde{X}$, we have $f_*(\gamma)\in Q_1$ and
    \begin{align*}
    qF_\nonu(\gamma x)-qF_\nonu(x)=&q_1(\eta_\nonu(f_*\gamma))\\
    =& w(f_*\gamma\widetilde{f}(x))-w(\widetilde{f}(x))
    \end{align*}
    which means the vector-valued holomorphic map
    $$H\coloneqq qF_\nonu-w\circ \widetilde{f}$$
    descends to $X_2$.    
\end{itemize}

We continue to get the transformation formulas for $U$ and $H$ under $m\in M$. Choose any $n\in N$ representing $ms$. Besides, we can also see $m$ as an element in $V$; due to the decomposition into unitary and non-unitary part, we can write $m=(m_\un,m_\nonu)$.
\begin{itemize}
    \item For any $x\in X_2$, 
    \begin{align*}
    U(mx)=&F_\un(mx)-h(\widetilde{f}(mx))\\
    =& T_\un(m)F_u(x)+c'_\un(n)-h(\widetilde{f}(x)) \quad \text{(Use \cref{eq: c' restricted to ker rho2 factor})}\\
    =& F_\un(x)+\varphi_\un(n)-h(\widetilde{f}(x)) \quad \text{(Use \cref{eq: varphi} and \cref{eq: transform on un and nonu})}\\
    =& U(x)+m_\un
    \end{align*}
    \item For $x\in X_2$, and $n\in N$,
    \begin{align*}
    H(nx)=&qF_\nonu(nx)-w(\widetilde{f}(nx))\\
    =&q_{1,z}(F_\nonu(x)+\varphi_\nonu(n))-w(\widetilde{f}(x))\\
    =&qF_\nonu(x)+q_{1,z}(m_\nonu)-w(\widetilde{f}(x))\\
    =& H(x)+q_{1,z}(m_\nonu)
    \end{align*}
    where $z=\phi(x)$ is the image under the natural projection $\phi: X_2\to X_1\xrightarrow{f_1} C_1$. Hence
    $$H(mx)=H(x)+q_{1,\phi(x)}(m_\nonu).$$    
\end{itemize}

Now we are ready to construct a plurisubharmonic function on $X_2$. Recall
$$V\otimes_\R\C=V_\C=V_\un\oplus V_\nonu\cong \C^s\oplus \C^{2r}.$$
Denote $V_\un^\R$ and $V_\nonu^\R$ as real forms of $V_\un$ and $V_\nonu$ respectively. For each $z\in C_1$, define a real linear map
\begin{align*}
\ell_z: V\to& V_\un^\R\oplus E_{1,z}\cong \R^{2r+s}\\ 
m\mapsto & (m_\un,q_{1,z}(m_\nonu))
\end{align*}
Since $q_{1,z}:V_\nonu\to E_1$ induces an isomorphism on real vector spaces $V_\nonu^\R\to E_1$, so is $\ell_z$.

Due to Steiness of $C_1$, choose $\psi$ to be a nonnegative strictly plurisubharmonic exhaustion function $\psi$ on $C_1$, and define
$$\Theta=\psi\circ \phi+ \norm{U}+\norm{H}:X_2\to \R_{\ge 0}.$$
We first show it is exhaustive. For any positive real number $a$, $\Theta^{-1}([0,a])\subseteq \phi^{-1}\circ \psi^{-1}([0,a])$. Since $\psi$ is exhaustive, $B\coloneqq \psi^{-1}([0,a])$ is compact; recall that $f_1:X_1\to C_1$ is proper, hence $f_1^{-1}(B)$ is also compact. For $p_{21}:X_2\to X_1$ the natural projection, we can find compact subset $S\subset X_2$ such that $p_{21}(S)=f_1^{-1}(B)$. Now for any $x\in \Theta^{-1}([0,a])\subset X_2$, we have $p_{21}(x)\in p_{21}\circ \phi^{-1}(B)\subset f_1^{-1}(B)$; we can find $y\in S$ such that $p_{21}(s)=p_{21}(x)$, thus there exists $m\in M$ such that $x=m.y$. 

For any $x\in X_2$, the transformation law of $m\in M$ on $(U,H)$ is 
\begin{equation}\label{eq: transformation law of U H}
(U,H)(x)=(U,H)(my)=(U,H)(y)+\ell_{\phi(y)}(m).
\end{equation}
Form $\Theta(x)\le a$ and $\psi\ge 0$, we know $\norm{U(x)}+\norm{H(x)}\le a$. Moreover, for $S$ compact, we have $\norm{U}(y)+\norm{H}(y)\le C_S$ for any $y\in S$. Since $\ell_{\phi(x)}$ is an isomorphism, for compact subset $B$, we can find a constant $C_B$ such that $\norm{\ell(z)}\ge C_B\norm{z}$ for any $z\in B$. Now we get
$$C_B\norm{m}\le \norm{\ell_{\phi(y)}(m)}\le \norm{(U,H)(x)}+\norm{(U,H)(y)}\le a+C_S.$$
Thus $\norm{m}$ is bounded; due to $M$-action on $X_2$ is properly discontinuous, we have only finitely many such $m\in M$. In conclusion, we have
$$x\in \bigcup_{m\in M_a} mS\implies \Theta^{-1}([0,a])\subset \bigcup_{m\in M_a} mS$$
where $M_a$ is finite. This shows that $\Theta^{-1}([0,a])$ is compact for any $a\in \R$, i.e., $\Theta$ is exhaustive. 

Next, we analyze the degenerate locus of the Levi form of $\Theta$. Recall that $H$ is holomorphic and $U$ (as a real-valued function) is pluriharmonic, we have
$$\sqrt{-1}\partial\pbar \Theta=\phi^*\sqrt{-1}\partial\pbar \psi+2\sqrt{-1}\sum_{j=1}^s\partial U_j\wedge \overline{\partial U_j}+\sqrt{-1}\sum_{k=1}^r \partial H_k\wedge \overline{\partial H_k}.$$
Denote 
$$Z=\{x\in X_2: d\phi\wedge \partial U_j=0, d\phi\wedge \partial H_k=0,\forall 1\le j\le s, 1\le k\le r\}.$$
Thus $\sqrt{-1}\partial\pbar\Theta$ is strictly positive definition outside of $Z$. We claim that $Z$ is proper. Otherwise, both $U$ and $H$ would be constant on the fiber of $\phi$ which is connected by an obvious argumennt, and this contradicts \cref{eq: transformation law of U H}. By Narasimhan's theorem (\cite[Lemma 3.1]{KatzarkovRamachandran98}), a complex surface admitting a generically strictly plurisubharmonic exhaustion function is holomorphically convex. Consider the tower $X_\rho\to X_2\to X$. Now $X_2$ is holomorphically convex, and its Cartan--Remmert reduction is of complex dimension two, because $\Theta$ is generically strictly plurisubharmonic. By \cref{prop: Napier and Lasell-Ramachandran}, we know that $X_\rho$ is holomorphically convex.

\subsection{Case \ref{it: E has two ends}: \texorpdfstring{$E$}{E} has two ends}\label{subsec: Case B}
For \ref{it: E has two ends}, up to taking finite-index reduction, we assume $E\cong \Z$, and we have, for $\sigma$ the semisimplification of $\rho$, that
$$\sigma: \Gamma\to \Z.$$ 
Recall briefly the conditions that we are working with: $D\subset G(\C)$ is a finitely generated Zariski dense subgroup of a connected complex linear algebraic group $G(\C)$ over $\C$, and the image of $D$ in $G^\red=G/R_u(G)$ is infinite cyclic, see \cref{subsec: initial reduction}. 

Since $E\cong\Z$ is abelian, its Zariski closure
$T=\overline{E}^{\mathrm{Zar}}$ is also abelian; moreover, $T\cong G/R_u(G)$ is connected and reductive. As every connected commutative reductive algebraic group over $\C$ is an algebraic torus, we conclude that $T\cong(\C^*)^r$ for some $r\ge 1$. Consequently, by the Levi decomposition, $$G=R_u(G)\rtimes T.$$
Denote $U=R_u(G)$, and consider the action of $T$ on $U_\ab=U/[U,U]$. Since $U_\ab$ is a vector group and $T$ is an algebraic torus, this representation
decomposes into a direct sum of one-dimensional
$T$-invariant subspaces. We claim that the $T$-action on $U$ is trivial if and only if $T$-action on $U_\ab$ is. To see this, let $\fku$ be the Lie algebra of $U$, which is nilpotent. Consider the action of torus $T$ on nilpotent Lie algebra $\fku$; then $T$ action on $\fku/[\fku,\fku]$ is trivial iff $T$ action on $\fku$ is trivial. By taking the exponential map, the claim in verified.

Now, we consider the following two cases:\\
\textbf{Case 1:} $T$-action on $U$ is trivial.

Then $G=U\times T$ which is nilpotent, and $D\subset G$ is a torsion free nilpotent subgroup. Therefore, $X_\rho$ is holomorphically convex by \cref{thm: nilp cover}.

\noindent\textbf{Case 2:} $T$-action on $U$ is non-trivial.

Then there exists a non-trivial weight $\chi: T\to \C^*$ and denote the corresponding weight space as $(U_\ab)_\chi$.
    
The following argument is inspired by \cite[Proof of Theorem 1]{Delzant08}. Take any nonzero linear functional $\ell$ on $(U_{\ab})_\chi$. Let $\theta: U\to (\C,+)$ be a group homomorphism defined as 
$$\theta: U\to U_\ab\to (U_\ab)_\chi\xrightarrow{\ell}\C,$$
then $\theta(t.u)=\chi(t)\theta(u)$ and $\theta(u_1u_2)=\theta(u_1)+\theta(u_2)$. Consider the following surjection on algebraic groups:
$$p: G=U\rtimes T\to\C\rtimes\C^*\mathrel{=:}\mathrm{Aff}_1(\C).$$
For any $\gamma\in \Gamma$, write $\rho(\gamma)=(u_\gamma,t_\gamma)\in G$, and consider the following composition $p\circ \rho: \Gamma\to \mathrm{Aff}_1(\C)$:
$$\gamma\mapsto \begin{pmatrix}
        \xi(\gamma) & \zeta(\gamma)\\
        0 & 1
    \end{pmatrix}\coloneqq \begin{pmatrix}
        \chi(t_\gamma) & \theta(u_\gamma)\\
        0 & 1
\end{pmatrix},$$
then $\zeta:\Gamma\to \C$ satisfies
$$\zeta(\gamma_1\gamma_2)=\xi(\gamma_1)\zeta(\gamma_2)+\zeta(\gamma_1).$$
In other words, $[\zeta]\in H^1(\Gamma;\C_\xi)$. We claim that it is nonzero. Indeed, since $D=\rho(\Gamma)$ is Zariski dense in $G$ and $p$ is surjective, $p(D)$ is Zariski dense in $\Aff_1(\C)$. Suppose, to the contrary, that $[\zeta]=0$. Then there exists $c\in\C$ such that
$\zeta(\gamma)=(\xi(\gamma)-1)c$ for every $\gamma\in\Gamma$. Consequently,
$$p(\rho(\gamma))=\begin{pmatrix}
\xi(\gamma)&(\xi(\gamma)-1)c\\
    0&1
\end{pmatrix}.$$
has a fixed point $(-c,1)^t$. Hence $p(D)$ is contained
in the stabilizer of this point, which is a proper
Zariski-closed subgroup of $\Aff_1(\C)$, contradicting the Zariski density of $p(D)$. Therefore, we proved that $0\ne[\zeta]\in H^1(\Gamma;\C_\xi)$. Moreover, $\xi$ is non-torsion. Otherwise, let $\xi^k=1$ for some positive integer $k$. Let $t\in T$ be a generator of $E$, from $\xi=\chi\circ \sigma$ with $\sigma(\Gamma)=E$ is Zariski dense in $T$, we know $\chi^k(t)=1$; due to $T=\overline{E}^\Zar$, we have $\chi^k|_T=1$. Since $T$ is connected, we have $\chi=1$; contradicting the assumption that $\chi$ is nontrivial.

Now apply Delzant's theorem on the rank one $\C$-jump loci (see \cite[Theorem~5]{Delzant08}), we have a holomorphic fibration $f:X\to C$ through which $\xi$ factors, and $C$ attains a hyperbolic orbifold structure from $f$. We briefly recall the main ideas of his proof when the valuation is non-archimedeamn: firstly, for $\xi$ is non-torsion, assume that we can find a non-archimedean valuation $v$ such that $v\circ \xi$ in a nonzero real character; since $\xi$ lies in the rank one jump loci of $\Gamma$ over $\C$, it is well-know that $v\circ \xi$ lies in the complement of the BNS-invariant (see \cite[Proposition~1]{Delzant08} or \cite[Theorem~10.1]{PapadimaSuciu10} for a more general conclusion); By Delzant's explanation on the BNS-invariant for K\"ahler groups \cite{Delzant10}, the BNS-invariant complement corresponds to a hyperbolic holomorphic fibration, through which $v\circ \xi$ factors; a delicate argument using action on trees associated with $v$ shows that $\xi$ itself factors through this fibration (see \cite[Proposition~2]{Delzant08}). Another explanation of this result using tropical geometry is given by the author and Yongqiang Liu in \cite{LiuLiuTwistedJump}.

Observe that for 
$$\sigma:\Gamma\to E\cong \Z,\quad \xi=\chi\circ \sigma:\Gamma\to \C^*,$$
the $\chi$ is non-torsion implies that $\ker(\sigma)=\ker(\xi)$. Now $\xi$ factors through $f:X\to C$, written as $\xi=\xi_C\circ f_*^\orb$. Consider the associated short exact sequence 
$$1\to N\to \Gamma\to \pi_1^\orb(C)\to 1.$$
Then $N=\ker(f_*^\orb)\le \ker(\xi)=\ker(\sigma)$. Since $\sigma$ is the semisimplification of $\rho$, this means $\rho(N)\subset R_u(G)$ and $\rho(N)$ is torsion-free nilpotent, and $D/\rho(N)\cong \Z$ is infinite cyclic with $D\cong \rho(\Gamma)$, which implies $D/\rho(N)$ is infinite. By taking suitable finite coverings of $C$ and $X$ respectively and assume that $\rho(N)$ is infinite, all the conditions of \cref{prop: for cartan reduction of dim one} are satisfied, and we know that $X_\rho$ is holomorphically convex. Note that the case when $\rho(N)$ is finite is discussed right below \cref{prop: for cartan reduction of dim one}. The proof of \cref{thm: linear cover} is complete.

\section{Remark on two-ended coverings}\label{sec: Remark on two-ended coverings}

In this section, we study two-ended coverings over compact complex manifolds and give a precise geometric criterion for when such a virtually $\Z$-covering is not holomorphically convex. After passing to an finite covering, we may first consider the case of a
$\Z$-covering.

The following observation is essential, which holds for any connected \textit{compact complex manifold}.
\begin{lemma}\label{lem: hc iff proper fibration at least two ends}
Let $X$ be a connected compact complex manifold, and $Y\to X$ be an infinite regular covering with at least two ends. Then $Y$ is holomorphically convex if and only if $Y$ admits a proper holomorphic map onto a Riemann surface $C$ with connected fibers.
\end{lemma}
\begin{proof}
One direction is easier: assume that we have a proper holomorphic fibration with connected fibers. Since $Y$ is noncompact and the map is proper, the Riemann surface $C$ is noncompact, hence Stein. Therefore, $Y$ is holomorphically convex; indeed, $Y\to C$ is the Cartan--Remmert reduction of $Y$.

Conversely, assume that $Y$ is holomorphically convex. Let $r:Y\to R$ be its Cartan--Remmert reduction. Since $R$ is a connected normal Stein space, if $\dim_\C R\ge 2$, it is well-known that $R$ has exactly one end (\cite[Corollary~4.10]{BuanicuaStuanuac}). Since $r$ is proper with connected fibers, $Y$ and $R$ have the same number of ends. But $Y$ has at least two ends by assumption, which leads to a contradiction.
\end{proof}
\begin{remark}\label{rmk: NR three ends}
This shows that, in the three-ends theorem of Napier--Ramachandran \cite[Theorem~1]{NR95}, which states that any regular covering of a compact K\"ahler manifold with at least three ends admits a proper holomorphic fibration onto a Riemann surface with connected fibers, this seemingly stronger conclusion is in fact equivalent to the holomorphic convexity of the covering.
\end{remark}

In particular, the above lemma applied to a regular $\Z$-covering of a compact complex manifold says that 
\begin{corollary}\label{cor: two ends hc iff fibration}
Let $X$ be a connected compact complex manifold, and
$\chi:\pi_1(X)\twoheadrightarrow\Z$ be a surjective group
homomorphism. Denote by $X_\chi$ the corresponding $\Z$-covering of $X$. Then $X_\chi$ is holomorphically convex if and only if there exists a holomorphic fibration
$$f:X\to C$$
onto a compact Riemann surface $C$ with $g(C)\ge 1$ through
which $\chi$ factors, i.e., there exists
$\chi_C:\pi_1(C)\to\Z$ such that $\chi=\chi_C\circ f_*$.
\end{corollary}
\begin{proof}
We only need to show how to descend the proper holomorphic fibration on $X_\chi$ to that on $X$. Note that the Cartan--Remmert reduction
$r:X_\chi\to R$ is functorial (see
\cref{subsec: Holomorphic fibration from Cartan--Remmert reduction}),
so the $\Z$-deck transformations on $X_\chi$ induce
holomorphic automorphisms of $R$.

We first observe that the induced $\Z$-action on $R$ is free and properly discontinuous. Indeed, if a nontrivial deck transformation fixed a point of $R$, then its infinite cyclic subgroup would preserve the corresponding compact fiber of $r$, contradicting the proper discontinuity of the deck action on $X_\chi$. Moreover, since $r$ is proper, the proper discontinuity of the action on $X_\chi$ implies the same property for the induced action on $R$. Consequently, $r$ descends to a holomorphic fibration
$$f:X\to C\coloneqq R/\Z.$$
Since the induced action is free and properly discontinuous, $C$ is smooth; as the image of the compact manifold $X$, $C$ is also compact. Since $R\to C$ is an infinite cyclic covering, we have $g(C)\ge 1$. Finally, the covering $X_\chi\to X$ is the pullback of $R\to C$ via $f$, so $\chi$ factors through $f_*$, as required.
\end{proof}

Holomorphic fibrations onto Riemann surfaces are closely related to the Bieri--Neumann--Strebel (BNS) invariant of K\"ahler groups, as established by Delzant \cite{Delzant10} using Simpson's Lefschetz theorem \cite{Simpson93Lef}.

More precisely, let $X$ be a compact K\"ahler manifold and $G=\pi_1(X)$. Delzant's theorem states that a nonzero real character $\chi:G\to\R$ factors through a \textit{hyperbolic} holomorphic fibration $f:X\to C$ if and only if $[\chi]\in\Sigma^1(G)^\complement$. Here, hyperbolicity means that $C$, equipped with the natural orbifold structure induced by $f$, is a hyperbolic orbifold. In particular, since $\chi$ induces a nonzero real character on $\pi_1(C)$, we have $g(C)\ge 1$. Thus, either $g(C)\ge 2$, or $g(C)=1$ and $f$ has at least one multiple fiber. Now we can give the following criterion of holomorphic convexity for $\Z$-coverings of compact K\"ahler manifolds.
\begin{proposition}
Let $X$ be a compact K\"ahler manifold, $G=\pi_1(X)$, and $Y$ be a regular $\Z$ covering of $X$ associated with $\chi:\pi_1(X)\twoheadrightarrow \Z$, then $Y$ is holomorphically convex if and only if one of the following two mutually exclusive conditions holds:
\begin{itemize}
    \item $[\chi]\in \Sigma^1(G)^\complement$;
    \item there exists a holomorphic fibration $f:X\to E$ over an elliptic curve with no multiple fiber such that $\chi$ factors through $f$.
\end{itemize}
\end{proposition}

Combining \cref{lem: hc iff proper fibration at least two ends} with \cref{thm: linear cover} gives the following criterion for determining whether a linear Galois covering of a compact K\"ahler surface is holomorphically convex.

\begin{corollary}
Let $X$ be a compact K\"ahler surface, and let
$Y\to X$ be a connected linear regular covering
with infinite Galois group $G$. Then $Y$ is not
holomorphically convex if and only if the following
conditions hold:
\begin{itemize}
    \item $G$ is virtually $\Z$;
    \item For any infinite cyclic subgroup $G'\subseteq G$
    of finite index, let $X'=Y/G'$ be the corresponding
    finite \'etale covering of $X$, and let
    $\chi':\pi_1(X')\twoheadrightarrow G'\cong\Z$
    be the character defining $Y\to X'$.
    Then $\chi'$ does not factor through any
    holomorphic fibration from $X'$ onto a
    compact Riemann surface.
\end{itemize}
\end{corollary}

\begin{proof}
If $Y$ is not holomorphically convex, by
\cref{thm: linear cover}, $G$ is virtually $\Z$.
By \cref{cor: two ends hc iff fibration}, we know
that such a holomorphic fibration on $X'$ through
which $\chi'$ factors does not exist.

Conversely, given the two conditions, we can apply
\cref{cor: two ends hc iff fibration} to conclude that
$Y$ is not holomorphically convex.
\end{proof}

\section*{Acknowledgments}
This paper is the final one in a series of papers arising from a research project proposed to me by Professor Mohan Ramachandran during my Ph.D. studies. I would like to express my sincere gratitude to him for introducing me to this project.

The author is partially supported by the National Natural Science Foundation of China (NSFC, Grant No. 12501105). 

\section*{Declaration of AI Use}
AI tools were used primarily for language editing and improving mathematical exposition, with limited assistance in discussing and checking selected technical details of proofs. The main research ideas, mathematical results, overall proof strategy, and the substantial majority of the mathematical arguments were developed independently by the author. The author has reviewed all AI-assisted content and takes full responsibility for the correctness and final content of the manuscript.

\bibliographystyle{ssmfalpha}
\bibliography{reference}

\end{document}